\documentclass[10pt]{article}
\usepackage{amsfonts}
\usepackage{bbm} 
\usepackage{amssymb,amsmath,graphicx,acronym,amsfonts,amsthm,enumitem}
\usepackage{algorithm, algorithmic,float}
\usepackage{longtable}
\usepackage{booktabs}
\usepackage{multirow}
\usepackage{makecell}
\usepackage{graphicx}
 \usepackage{subfigure}
\usepackage{float}
\usepackage{lscape}
\usepackage{epstopdf}
\usepackage[table]{xcolor}
\usepackage{cite}
\usepackage{caption}
\usepackage[colorlinks,linkcolor=blue,anchorcolor=blue,citecolor=blue]{hyperref}
\newtheorem{theorem}{Theorem}[section]
\newtheorem{corollary}{Corollary}[section]

\newtheorem{lemma}{Lemma}[section]
\newtheorem{definition}{Definition}
\newtheorem{example}{Example}[section]
\newtheorem{Theorem}{Theorem}[section]
\newtheorem{Lemma}{Lemma}[section]
\newtheorem{Definition}{Definition}[section]
\newtheorem{Proposition}{Proposition}[section]
\newtheorem{Example}{Example}[section]
\newtheorem*{Assumption}{Assumption}
\newtheorem*{Assumptions}{Assumptions}
\newtheorem{Algorithm}{Algorithm}

\newtheorem{Remark}{Remark}[section]

\def\be{\begin{Example}}
\def\ee{\end{Example}}
\def\bt{\begin{theorem}}
\def\et{\end{theorem}\vskip 6pt}
\def\bl{\begin{lemma}}
\def\el{\end{lemma}}
\def\bl{\begin{lemma}}
\def\ep{\end{Proposition}}
\def\bp{\begin{Proposition}}
\def\bd{\begin{definition}}
\def\ed{\end{definition}}

\def\qed{\hfill{$\Box$}\vskip 5pt}
\def\ba{\begin{Algorithm}}
\def\ea{\end{Algorithm}}
\def\bs{\begin{Assumption}}
\def\es{\end{Assumption}}
\def\bs{\begin{Assumptions}}
\def\es{\end{Assumptions}}
\def\br{\begin{Remark}}
\def\er{\end{Remark}}
\def\bt{\begin{Theorem}}
\def\be{\begin{Example}}
\def\ee{\end{Example}}
\def\et{\end{Theorem}}
\def\ba{\begin{Algorithm}}
\def\ea{\end{Algorithm}}
\def\bl{\begin{Lemma}}
\def\el{\end{Lemma}}
\def\ep{\end{Proposition}}
\def\bp{\begin{Proposition}}
\def\bd{\begin{Definition}}
\def\ed{\end{Definition}}
\def\beeq{\begin{equation}}
\def\eneq{\end{equation}}
\def\bc{\begin{corollary}}
\def\ec{\end{corollary}}
\def\proof{\noindent\it Proof. \hspace{1mm}\rm}
\input epsf
\begin{document}
\captionsetup[figure]{labelfont={bf},labelformat={default},labelsep=period,name={Fig.}}

\title{\bf Nonmonotone Conjugate Gradient Methods for  Multiobjective Optimization Problems on Riemannian Manifolds}

\author{Jiawei Chen\footnote{ School of Mathematics and Statistics, Southwest
University, Chongqing, 400715, China, E-mail: j.w.chen713@163.com.},\quad Kaiping Liu\footnote{ School of Mathematics and Statistics, Southwest
University, Chongqing, 400715, China,  E-mail: kaipliu@163.com.},\quad Yibing Lv\footnote{School of Information and Mathematics, Yangtze University, Jingzhou 434023, China,  E-mail: Yibinglv@yangtzeu.edu.cn.},\quad
Jianwen Peng\footnote{School of Mathematical Sciences, Chongqing Normal University, Chongqing, 401331, China, E-mail: jwpeng168@hotmail.com},
\quad
Jen-Chih Yao\footnote{Research Center for Interneural Computing, China Medical University, Taichung 40447, Taiwan, E-mail: yaojc@mail.cmu.edu.tw.}}
\date{}
\maketitle

\begin{abstract}
In this paper,  the nonmonotone line search techniques, such as max-type and average-type (Zhang-Hager) nonmonotone line search techniques, are introduced on  Riemannian manifolds. By these nonmonotone line searches,
 we develop a nonmonotone conjugate gradient method framework for solving multiobjective optimization problems on Riemannian manifolds.
  The convergence results of the proposed nonmonotone method are established under the general conjugate parameter condition that guarantees the sufficient descent property of the search directions.
   The linear convergence rate of the objective values is also established under the general conjugate parameter condition and the vector Polyak-{\L}ojasiewicz inequality. Moreover, a novel conjugate parameter is introduced for multiobjective optimization problems on Riemannian manifolds by combining Conjugate-Descent (CD) and Dai-Yuan (DY) conjugate parameters. The new conjugate parameter, CD and DY conjugate parameters are proved to satisfy the general conjugate parameter condition. Then the convergence and linear convergence rate of the proposed nonmonotone methods are derived for the three conjugate parameters.
     Finally, numerical examples of multiobjective problems with different numbers of objective functions and dimensions on manifolds verify the effectiveness and practicability of the proposed methods.


\vskip 6pt


\end{abstract}
\section{Introduction}
In the fields of operations management\cite{e84}, economics \cite{tc07,fw14}, location science \cite{cc95,f01,LY25}, and machine learning \cite{sk18,y21}, decision-makers are frequently confronted with the need to  optimize multiple interacting or conflicting objectives simultaneously. Multiobjective optimization has emerged as a key model for addressing such problems. For the aforesaid reasons, multiobjective optimization problems (MOP) have been achieved fruitful results in the theory and numerical methods; see \cite{Jahn,AnsariKY,Chendai,AVHZ,g68,f00,d05,di04,f09,wh19,cy07,b05,clqy25,q11,p14,lp18,ChenBaiYOQ,Debdas} and the references therein.

 The general form of an MOP can be expressed as follows:
\begin{equation}\label{mop1}
\min\limits_{\omega\in \mathbb{R}^n}~G(\omega):=\left(G_1(\omega),G_2(\omega),\ldots,G_m(\omega)\right)^{\top},
\end{equation}
where $G:\mathbb{R}^n\rightarrow \mathbb{R}^m$ is a vector-valued function.
Developing efficient and scalable methods
for MOPs is a major research direction in
optimization. Existing methodologies for MOP can be broadly classified into two major categories: scalarization methods and gradient-based methods. One primary approach is the scalarization method \cite{g68}, which transforms a multiobjective problem into the single-objective problem. A key limitation of this approach, however, is its reliance on a priori information such as the  relative importance of each objective and the coefficient parameters related to the objective. Since the relative importance of each objective is generally unknown in advance, appropriate weight parameters must be specified, effectively imposing a predefined preference ordering among the objectives. In contrast, a second category of methods has emerged that does not require such prior information. These include gradient-based methods such as the multiobjective steepest descent method \cite{f00,d05},  projected gradient algorithm \cite{di04}, Newton methods \cite{f09, wh19}, proximal point algorithm \cite{cy07, b05}, quasi-Newton methods \cite{q11,p14}, and conjugate gradient methods \cite{lp18,ChenBaiYOQ}. These methods are extensions of the corresponding methods in single-objective optimization.

It is well-known that some constrained optimization problems in Euclidean space can be reformulated as
unconstrained problems on Riemannian
manifolds \cite{am08,bf12}. Riemannian optimization methods have demonstrated significant advantages in many applications, such as matrix completion, principal component analysis, image processing, eigenvalue problem, and
shape analysis; see \cite{am08, b23, rw12, pj17, nh23} and the references therein. In recent years, the concepts and
techniques in optimization methods have gradually been extended
from the Euclidean space to more complex Riemannian
manifolds \cite{bf12, hg15, lw08, hs18, lh19, hw22}. The convex analysis, optimization theory and algorithms have gradually begun to be studied under the framework of manifolds. The rise of this research direction makes the MOPs on manifolds attract wide attention, and promotes the rapid development of this field; see \cite{bf12, bn13, b13, b18, e23, n23, cf25} and the references therein.
This inspires us to investigate the conjugate gradient algorithm for solving MOPs on Riemannian
manifolds.

We have noticed several existing studies of the Riemannian conjugate gradient method. Sato and Iwai \cite{si15} introduced a class of conjugate gradient methods on manifolds, and demonstrated the global convergence of the algorithm under scaling vector transport. Zhu \cite{z17} proposed two vector transports that satisfy the Ring-Wirth nonexpansive condition, establishing a novel Riemannian conjugate gradient method for optimization on the Stiefel manifold. Zhu and Sato \cite{zs20} developed a Riemannian conjugate gradient approach under inverse retraction, using the Fletcher-Reeves and the Dai-Yuan conjugate parameters to prove convergence. Sato \cite{s22} pointed out that research on Riemannian conjugate gradient methods remains limited. He unified existing Riemannian conjugate gradient methods, illustrated the convergence conditions for these methods, and introduced a comprehensive algorithmic framework. Tang et al. \cite{tt23} combined the spectral gradient and conjugate gradient methods to propose a spectral conjugate gradient approach for Riemannian optimization. Salihu et al. \cite{sk24} introduced a new effective conjugate gradient parameter, and developed a new algorithm with proven global convergence. Nevertheless, the research mentioned above deals only with single-objective optimization on manifolds. To the best of our knowledge, there were only two studies on conjugate gradient algorithms for multiobjective optimization on manifolds. One is the multiobjective Riemannian conjugate gradient method proposed by Najafi and Hajarian \cite{n23}, which extended the Zoutendijk condition to multiobjective Riemannian optimization for the first time, thereby demonstrating the convergence. The other is the nonlinear conjugate gradient method for vector optimization on Riemannian manifolds introduced by Chen et al. \cite{cf25}, which discussed several conjugate parameters and proved convergence of the algorithm.

It should be noted, however, that all the algorithms mentioned above belong to the category of monotone conjugate gradient methods. Such methods generate a non-increasing sequence of objective function values, preventing any increase across all objectives throughout the iterations. While this ensures stability, the strict monotonicity may hinder convergence rate and increase the risk of the algorithm becoming trapped in a locally optimal solution. For the conjugate gradient methods with nonmonotone line search, there are also some important works for single-objective optimization on Euclidean space. Liu et al.
\cite{lj99} established a class of max-type nonmonotone conjugate gradient method, and illustrated the competitiveness of the nonmonotone algorithm by combining Polak-Ribi\`{e}re-Polyak and Hestenes-Stiefel conjugate parameters. Dai \cite{d02} proposed a novel max-type nonmonotone conjugate gradient algorithm which did not use the restart strategy, and showed the efficiency and robustness of this method. Shi et al. \cite{sw10} presented a nonmonotone conjugate gradient method with the Liu-Storey  parameter, and
proved linear convergence of the algorithm under suitable
assumptions.
 Zhang and Hager \cite{zh04} proposed a new average-type nonmonotone line search method, which used less calculation than the monotone or max-type nonmonotone method. In addition, Mita et al. \cite{mf19} first presented a nonmonotone line search method for multiobjective optimization, and demonstrated that every accumulation point of the sequence generated by the nonmonotone steepest descent method and Newton method is a Pareto critical point. This provided a key basis for the study of nonmonotone algorithms for multiobjective optimization.
 So, it is interesting to develop efficient nonmonotone algorithms for MOP on manifolds. Li and Lal \cite{ll23} developed a nonmonotone
quasi-Newton method for multiobjective optimization
on Riemannian manifolds. Their method computes search
directions by minimizing a maximum of quadratic models
with positive definite Hessian
approximations of objective functions and employs an average-type nonmonotone
Armijo backtracking line search. They established
the convergence of this method under twice continuously differentiable objective functions and additional assumptions on the
Hessian approximations.

Inspired by the above works, we consider the average-type and the max-type nonmonotone line search techniques  for MOPs on Riemannian manifolds and develop the first multiobjective Riemannian nonmonotone conjugate gradient method (MRNCGM).
It is worth pointing out that
our algorithm extends the algorithm \cite{n23} by using
nonmonotone line searches. It relies only
on first-order information and supports
both average-type and max-type nonmonotone Wolfe line searches which is different from  the nonmonotone
quasi-Newton method \cite{ll23}.
Based on the retraction and vector transport,
we prove the existence of acceptable step
sizes for both line searches.
 The convergence results of our algorithms with both line search strategies are established without any convexity hypothesis, which improve the convergence results of  \cite{n23} since
  the assumption for vector transport that $\|\mathcal{T}_{\alpha_td^t}(d^t)\|_{\omega^{t+1}}\leq\|d^t\|_{\omega^t}$, which is necessary in  \cite{n23}, is no longer needed in the convergence  proof of our algorithms. For
   MRNCGM with the average-type nonmonotone line search, the linear convergence rate of the objective values is derived.
   In order to show the applicability,  a new conjugate parameter is introduced by combining the characteristics of both
   Conjugate-Descent (CD) and Dai-Yuan (DY) conjugate parameters.
  Moreover,
  we show that the new conjugate parameter, CD and DY conjugate parameters can
ensure sufficient descent property of the search directions.
   As special cases, we obtain the convergence and linear convergence rate of the proposed
   nonmonotone methods with the three conjugate parameters.
   Finally, numerical examples are provided to evaluate the performance of the proposed algorithm
   which validate its advantages and competitiveness.

The main contributions in this paper are summarized as follows:
\begin{enumerate}
  \item[{\rm (i)}]
   A vector Polyak-{\L}ojasiewicz inequality and
the average-type and the max-type nonmonotone line search techniques for MOPs are extended from Euclidean space to Riemannian manifolds.
We develop a MRNCGM framework with a general conjugate parameter.

 \item[{\rm (ii)}] The convergence results of the MRNCGMs with general conjugate parameter that satisfy sufficient descent conditions are established without the condition $\|\mathcal{T}_{\alpha_td^t}(d^t)\|_{\omega^{t+1}}\leq\|d^t\|_{\omega^t}$ and any convexity hypothesis. The convergence results improve the convergence results of  \cite{n23} even in the monotone Wolfe line search situations. Moreover,  we present the linear convergence rate of the MRNCGM with the average-type nonmonotone line search under the general conjugate parameter condition and vector Polyak-{\L}ojasiewicz inequality.

 \item[{\rm (iii)}]
 A new conjugate parameter is introduced by combining the characteristics of both CD and DY conjugate parameters on Riemannian manifolds. We also show that the search directions generated by MRNCGMs with the new conjugate parameter, CD and DY conjugate parameters  satisfy the sufficient descent property. As special cases, the convergence results of the proposed nonmonotone methods  are also derived when the three conjugate parameters are adopted.
\end{enumerate}

The remaining part of this paper is organized as follows. In Section \ref{secpre}, we recall some basic notations, concepts and facts on Riemannian manifolds.  In Section \ref{sec_alg}, we introduce two nonmonotone conjugate gradient methods
for multiobjective optimization on Riemannian manifolds, and establish the convergence of the proposed method without convexity hypothesis.  Linear convergence rate of the MRNCGM with the average-type nonmonotone line search is also established under suitable assumptions in Section \ref{secra}.
In Section \ref{secsp},  a new conjugate parameter is introduced by combining the characteristics of both CD and DY conjugate parameters on Riemannian manifolds. The search directions generated by MRNCGMs with the new conjugate parameter, CD and DY conjugate parameters are proved to satisfy the sufficient descent property. As special cases, we derive the convergence results of the proposed nonmonotone methods with the three conjugate parameters.
Numerical experiments  illustrate the competitiveness of the proposed methods in Section \ref{secex}. Finally, we conclude the conclusions.

\section{Preliminaries}\label{secpre}

Let
 $\mathbb{R}_{+}^{m} $
and $\mathbb{R}_{++}^{m} $ be respectively the non-negative orthant and positive orthant of an $m$-dimensional Euclidean space $\mathbb{R}^{m} $ with the norm $\|\cdot\|$, and let $\mathcal{M}$ be a smooth manifold \cite{l13,b23} equipped with a Riemannian metric $\langle\cdot,\cdot \rangle_\omega$, which is a positive-definite bilinear form on each tangent space $T_\omega \mathcal{M}$ at every $\omega\in \mathcal{M}$,  $\|\cdot\|_\omega$ denotes the norm induced by this Riemannian metric, i.e., if $y\in T_\omega \mathcal{M}$, then $\|y\|_\omega=\sqrt{\langle y,y \rangle_\omega}$. Besides, $\|y\|_\omega$ is continuous with respect to $\omega$.  Note that $\mathbb{R}^m$ is a special case of a flat Riemannian manifold \cite{am08,bf12}, the  notions in Euclidean space naturally extend to the Riemannian manifold.
Set $\langle m\rangle:=\{1,2,\ldots,m\}$.
  For $\omega,z \in \mathbb{R}^m$, the partial
order $\omega \preceq z$ if and only if $z-\omega \in \mathbb{R}_+^m$. Similarly, the partial
order $\omega \prec z$ if and only if $z-\omega \in \mathbb{R}_{++}^m$.

\subsection{Basic notions}
In this subsection, we recall several useful definitions on Riemannian manifolds.

\bd{\rm \cite{am08}}
Let $f: \mathcal{M}\rightarrow \mathcal{N}$ be a smooth mapping between two manifolds $\mathcal{M}$ and $\mathcal{N}$. If the mapping
$Df(\omega): T_\omega \mathcal{M}\rightarrow T_{f(\omega)} \mathcal{N}$ $\left(p\mapsto Df(\omega)[p]\right)$ is a linear mapping, $Df(\omega)$ is called the differential of $f$ at $\omega$.
\ed

\bd\label{gra}{\rm \cite[Riemannian gradient]{am08}}
Let the real-valued function $h:\mathcal{M}\rightarrow \mathbb{R}$ be smooth. The gradient ${\rm grad} h(\omega) \in T_\omega \mathcal{M}$ is called the Riemannian gradient of $h$ at $\omega \in \mathcal{M}$ iff,
$$D h(\omega)[p]=\langle{\rm grad} h(\omega),p\rangle_\omega, p\in T_\omega \mathcal{M},$$
where $D h(\omega)$ is the differential of $h$ at $\omega \in \mathcal{M}$.
\ed

We next give the concept of tangent bundle, which is useful to get the steepest descent direction.

\bd{\rm \cite[ Tangent bundle]{am08}} The tangent bundle of a smooth manifold $\mathcal{M}$ is the union of all tangent spaces of $\mathcal{M}$, i.e., $T\mathcal{M}:=\cup_{\omega \in \mathcal{M}}T_\omega \mathcal{M}$.
\ed

Due to the complex geometric structure of manifolds, it is essential to find a technique that allows a point $\omega$ to move in a prescribed tangent direction. The exponential mapping \cite{bf12,bn13}  is a straightforward way that transports tangent vectors to points on the manifold. However, the iterative process of the algorithm with exponential mapping may be time-consuming. To alleviate this cost, retraction has been introduced as a more efficient alternative \cite{e23,n23}.

\bd{\rm \cite[Retraction]{am08}} \label{retr}
A smooth mapping from tangent bundle $T\mathcal{M}$ to $\mathcal{M}$ is called the retraction $R$ on a manifold $\mathcal{M}$ iff, the following conditions hold:
\begin{enumerate}
  \item[{\rm (i)}]
 $R_\omega(0)=\omega$ for all $\omega \in \mathcal{M}$, where $0$ is the zero element in $T_\omega\mathcal{M}$;

 \item[{\rm (ii)}] $DR_\omega(0)=Id_{T_\omega\mathcal{M}}$ for all $\omega \in \mathcal{M}$, where $R_\omega$ denotes the restriction of $R$ to $T_\omega\mathcal{M}$, $DR_\omega(0)$ is the differential of $R_\omega$ at $0$, and $Id_{T_\omega\mathcal{M}}$ is the identity mapping, which implies that $DR_\omega(0)$ is the identity mapping on $T_\omega\mathcal{M}$, i.e., $DR_\omega(0)[d]=d$, for all $d \in T_\omega\mathcal{M}$.
\end{enumerate}
\ed

Note that vectors in different tangent spaces cannot
generally be added directly. We therefore
recall the definition of vector transport, which is a useful tool for transporting the vectors from
different tangent spaces while maintaining the original information.

\bd{\rm \cite[Vector transport]{am08}} \label{tran}
Let $T\mathcal{M}\oplus T\mathcal{M}$ be the Whitney sum, denoted by
$$T\mathcal{M}\oplus T\mathcal{M}=\{(x,y):x,y \in T_\omega\mathcal{M}, \omega \in \mathcal{M}\}. $$
A smooth mapping
$\mathcal{T}: T\mathcal{M}\oplus T\mathcal{M}\rightarrow T\mathcal{M}~\left((x,y)\mapsto \mathcal{T}_x(y)\right)$
is called the vector transport on a manifold $\mathcal{M}$ iff, for all $\omega \in \mathcal{M}$ and $x,y,z\in T_\omega\mathcal{M}$,
the following conditions hold:
\begin{enumerate}
  \item[{\rm (i)}]
 There exists a retraction $R$ such that $\mathcal{T}_x(y) \in T_{R_\omega(x)}\mathcal{M}$;

 \item[{\rm (ii)}]
        $\mathcal{T}_0(y)=y$;

 \item[{\rm (iii)}]
     $\mathcal{T}_x(\alpha y+\beta z)=\alpha\mathcal{T}_x( y)+\beta\mathcal{T}_x(z)$ for all $\alpha,\beta\in \mathbb{R}$.
\end{enumerate}
\ed

\subsection{MOP on Riemannian manifolds and related facts}
 In this subsection, we present the multiobjective optimization problem on Riemannian manifolds and related well-known results. Let $G: \mathcal{M}\rightarrow \mathbb{R}^m$ be a continuously differentiable vector-valued function, and $G_j: \mathcal{M}\rightarrow \mathbb{R}$ be continuously differentiable for $j\in\langle m\rangle$, and
 denote the Jacobian of $G: \mathcal{M}\rightarrow \mathbb{R}^m$ at $\omega$ by
$$ JG(\omega):=\left({\rm grad} G_1(\omega), {\rm grad} G_2(\omega),\ldots, {\rm grad} G_m(\omega) \right)^{\top}.$$

Now, we investigate the following multiobjective optimization problem on Riemannian manifolds:
\begin{equation}\label{mop2}
\min\limits_{\omega\in \mathcal{M}}~G(\omega):=\left(G_1(\omega),G_2(\omega),\ldots,G_m(\omega)\right)^{\top}.
\end{equation}

We next recall some notions such as Pareto optimal point, weakly Pareto optimal point and Pareto critical point for problem \eqref{mop2} presented in \cite{bf12}.

\bd{\rm \cite{bf12}}
 Let  $ \omega^* \in \mathcal{M}$.  $ \omega^* $ is called:
\begin{enumerate}
  \item[{\rm (i)}]
 a Pareto optimal solution of \eqref{mop2} iff, there is no $\omega \in \mathcal{M}$ such that
$G(\omega ) \preceq G(\omega^* )$~{\rm and} ~$G(\omega ) \neq G(\omega^*)$.

 \item[{\rm (ii)}]
     a weakly Pareto optimal solution of \eqref{mop2} iff, there exists no $\omega \in \mathcal{M}$ such that
          $G(\omega ) \prec G(\omega^* ).$

 \item[{\rm (iii)}]
    a Pareto critical or stationary point of \eqref{mop2} iff,
  $-\mathbb{R}^m_{++}\cap {\rm Im}(JG(\omega^*))=\emptyset$,
where  ${\rm Im}(JG(\omega^*))$  is    the image set of $JG(\omega^*)$, i.e.,
      $${\rm Im}(JG(\omega^*)):=\left\{ JG(\omega^*)p=\big(\langle{\rm grad} G_1(\omega^*),p\rangle,\langle {\rm grad} G_2(\omega^*),p\rangle,\ldots,\langle{\rm grad} G_m(\omega^*),p\rangle\big)^{\top}\, :\, p\in T_{\omega^*}\mathcal{M}\right\}.$$
\end{enumerate}
\ed

Note that $\omega^*\in \mathcal{M}$  is a Pareto critical point for \eqref{mop2} if and only if
 $\max_{j\in\langle m\rangle} \langle{\rm grad} G_j(\omega^*),p\rangle_{\omega^*}\geq 0$ for all $p\in T_{\omega^*} \mathcal{M}$.
For $\omega \in\mathcal{M}$, we introduce the function $g: \{\omega\}\times T_\omega \mathcal{M}\rightarrow \mathbb{R}$, defined by
$$g(\omega,p):=\max_{j\in\langle m\rangle}\langle {\rm grad} G_j(\omega),p\rangle_\omega.$$

Since the Riemannian metric $\langle\cdot,\cdot \rangle_\omega$ is positive-definite bilinear on each tangent space $T_\omega \mathcal{M}$ at every $\omega\in \mathcal{M}$, then for each  $\omega\in \mathcal{M}$, $ g(\omega,\cdot) $ is sublinear and
 \begin{align} \label{sub:sum}
 g(\omega,y+z) \leq g(\omega,y)+g(\omega,z),\,\, \forall\, y,z\in  T_\omega \mathcal{M}.
 \end{align}

The function $g$ can be used to characterize the descent directions and Pareto critical points for \eqref{mop2}.

\bl {\rm \cite{n23}}\label{gg} Let $\omega \in\mathcal{M}$. Then the following statements are valid:
\begin{enumerate}
 \item[{\rm (i)}]
 $p\in T_\omega \mathcal{M}$ is a descent direction for $G$ at $\omega$ if and only if $g(\omega,p)<0$;

 \item[{\rm (ii)}]
 $\omega \in \mathcal{M}$ is a Pareto critical point of \eqref{mop2} if and only if $g(\omega,p)\geq0$ for all $p\in T_\omega \mathcal{M}$.
\end{enumerate}
\el

The steepest descent direction $s:\mathcal{M}\rightarrow T\mathcal{M}$ of $G$ in \eqref{mop2} is defined by
\begin{equation}\label{s}
s(\omega):={\arg\min}_{p\in T_\omega \mathcal{M}} g(\omega,p)+\frac{1}{2}\|p\|^2_\omega,
\end{equation}
and the optimal value function $\nu:\mathcal{M}\rightarrow \mathbb{R}$ can be denoted as:
\begin{equation}\label{v}
\nu(\omega):=g(\omega,s(\omega))+\frac{1}{2}\|s(\omega)\|^2_\omega.
\end{equation}

The following properties of $s(\cdot)$ and $\nu(\cdot)$ for MOP \eqref{mop2} can be found in \cite{bn13}.

\bl {\rm \cite[Lemma 4.1]{bn13}}\label{bj} Let $\omega \in\mathcal{M}$. The following statements are valid:
\begin{enumerate}
  \item[{\rm (i)}]
 If $\omega $ is a Pareto critical point  of \eqref{mop2}, then $s(\omega) = 0$ and $\nu(\omega) = 0$;

\item[{\rm (ii)}] If $\omega$ is not a Pareto critical point of \eqref{mop2}, then $s(\omega)\neq0$, $\nu(\omega)< 0$, and $s(\omega)$ is a descent direction for $G$ at $\omega$;

\item[{\rm (iii)}] The mappings $s(\cdot)$ and $\nu(\cdot)$ are continuous.
\end{enumerate}
\el

It follows from \eqref{v} and Lemma \ref{bj} that $g(\omega,s(\omega))=0$ when
 $\omega \in\mathcal{M}$ is a Pareto critical point of problem \eqref{mop2}; moreover, if  $\omega \in\mathcal{M}$ is not a Pareto critical point of problem \eqref{mop2}, one has
\begin{align}\label{neg:1}
  g(\omega,s(\omega)) < -\frac{1}{2}\|s(\omega)\|^2_\omega<0.
\end{align}

Given $\omega^{t-1} \in \mathcal{M}$, $d^{t-1} \in T_{\omega^{t-1}}\mathcal{M}$,
we present the basic iterative sequence by:
\begin{align*}
\omega^t=R_{\omega^{t-1}}(\alpha_{t-1}d^{t-1}).
\end{align*}
In the basic iteration, $\omega^{t-1} $ can be regarded as the current iterative point,  $d^{t-1}$ can be viewed as the search direction at $\omega^{t-1}$, and $\alpha_{t-1}$ can be viewed as the step size at $\omega^{t-1}$. In particular, if $\mathcal{M}=\mathbb{R}^n$, then the above basic iteration is reduced to
  $$\omega^t=\omega^{t-1}+\alpha_{t-1}d^{t-1}.$$

For $\omega_1, \omega_2 \in \mathcal{M}$, it is evident that vector transport can move a vector in $T_{\omega_1}\mathcal{M}$ to $T_{\omega_2}\mathcal{M}$. In this work, we exploit differential retraction vector transport:
$$\mathcal{T}_{x}(y):=\mathcal{T}_{Rx}(y)=DR_\omega(x)[y],~{\rm for}~ x,y \in T_\omega\mathcal{M}, \omega \in \mathcal{M}.$$
We can compute a direction at $\omega^t \in \mathcal{M}$, as follows:
\begin{eqnarray}\label{d}
d^t=\left\{ \begin{array}{ll}
s(\omega^t),&t=0,\\
s(\omega^t)+\beta_t \mathcal{T}_{\alpha_{t-1}d^{t-1}}(d^{t-1}),&t\geq 1,\\
\end{array} \right.
\end{eqnarray}
where the parameters $\beta_t \in \mathbb{R}$, $\alpha_t\geq 0$, and $s(\omega^t)$ is defined by \eqref{s}. \eqref{d} can be a search direction of the Riemannian conjugate gradient method, and means that
 $$\mathcal{T}_{\alpha_{t-1}d^{t-1}}(d^{t-1})=d^{t-1},$$
when $\mathcal{M}=\mathbb{R}^n$.
 So, \eqref{d} is a Riemannian setting of conjugate gradient direction
\begin{eqnarray*}
d^t=\left\{ \begin{array}{ll}
s(\omega^t),&t=0,\\
s(\omega^t)+\beta_t d^{t-1},&t\geq 1,\\
\end{array} \right.
\end{eqnarray*}
in Euclidean space. Analogous to Euclidean space, the sufficient descent condition for the direction \eqref{d} is a key property of the multiobjective Riemannian conjugate gradient method, represented as follows \cite{n23}: there exists a constant $c>0$ such that
\begin{equation}\label{sd}
g(\omega^t,d^t)\leq c g(\omega^t,s(\omega^t)).
\end{equation}

\section{Multiobjective Riemannian nonmonotone conjugate gradient methods and their convergence}\label{sec_alg}
In this section, we present new nonmonotone conjugate gradient methods for multiobjective optimization problems on Riemannian manifolds by the nonmonotone line search techniques, such as max-type and average-type (Zhang-Hager) nonmonotone line search techniques, which are extended from finite Euclidean space to Riemannian manifolds and are proved to be well defined. Besides,
we present some results on step size and conjugate parameter of the proposed methods.
The convergence results of the proposed methods are established under some conditions.

\subsection{Multiobjective Riemannian nonmonotone conjugate gradient methods}

In this subsection, we present the nonmonotone conjugate gradient methods for problem \eqref{mop2} by the conjugate direction \eqref{d}, average-type and max-type nonmonotone line search technique and analyze some related properties on step size and conjugate parameter.

Now, we describe the MRNCGM as follows:

\begin{algorithm}[H]
{\small \caption{Multiobjective Riemannian nonmonotone conjugate gradient method (MRNCGM)}
\label{alg1}
\begin{algorithmic}[1]
\STATE  Choose an initial point $\omega^0 \in \mathcal{M}$ and a retraction $R$.
Let $\epsilon\geq 0$ be the stopping tolerance, $t=0$, $d^0:=s(\omega^0)$, $C^0:=G(\omega^0)$, $\eta,\delta  \in(0,1)$, $\sigma \in(\delta,1)$, $e:=(1,\ldots,1)^{\top}\in \mathbb{R}^m$, $q_0:=1$ and an  integer $P>0$.\\
\STATE\label{s2} If $|\nu(\omega^t)|\leq\epsilon$, then STOP.\\
\STATE {\bf If} $t>0$, then compute conjugate parameter $\beta_t$, and set
\begin{equation*}\label{xd}
d^t=s(\omega^t)+\beta_t \mathcal{T}_{\alpha_{t-1}d^{t-1}}(d^{t-1}).
\end{equation*}
~{\bf Else} set $d^t=s(\omega^t)$.\\
\STATE If average-type nonmonotone Wolfe line search (ANWLS) is selected, go to Step \ref{ave_non}. Otherwise, max-type nonmonotone Wolfe line search (MNWLS) is selected, go to Step \ref{max_non}. If ANWLS (MNWLS) is selected when $t=0$, it is set that ANWLS (MNWLS) is selected for any $t$.
\STATE\label{ave_non} Find a step size $\alpha_t>0$  such that
\begin{equation}\label{nwol1}
G(R_{\omega^t}(\alpha_td^t))\preceq C^t+\delta \alpha_tg(\omega^t,d^t)e,
\end{equation}
\begin{equation}\label{nwol2}
\sigma |g(\omega^t,d^t)|\geq |g(R_{\omega^t}(\alpha_td^t), \mathcal{T}_{\alpha_td^t}(d^t))|,
\end{equation}
go to the next step.
\STATE Let $\omega^{t+1}=R_{\omega^t}(\alpha_td^t)$. Update $q_t$ and $C^t$ as follows:
\begin{equation}
q_{t+1}=\eta q_t+1,\label{qk}
 \end{equation}
\begin{equation}\label{ave}
C^{t+1}=\frac{\eta q_t}{q_{t+1}}C^t+\frac{1}{q_{t+1}}G(\omega^{t+1}).
 \end{equation}
Go to Step \ref{zh}.
\STATE\label{max_non}
Find a step size $\alpha_t>0$  such that \eqref{nwol1}, \eqref{nwol2} and
\begin{equation}\label{maxc}
C^t_j=\max_{0\leq i\leq p(t)} G_j(\omega^{t-i}),~j\in \langle m\rangle,
\end{equation}
where $p(t)=\min\{t,P\}$. Go to the next step.
\STATE Let $\omega^{t+1}=R_{\omega^t}(\alpha_td^t)$, go to the next step.
\STATE \label{zh} Set $t=t+1$ and return to Step \ref{s2}.
\end{algorithmic}}
\end{algorithm}

\br
\begin{enumerate}
  \item[{\rm (i)}]
This method can be categorized into two types based on the choice in step 4: the average-type nonmonotone conjugate gradient method and the max-type nonmonotone conjugate gradient method. In other words,  if ANWLS is chosen in the initial step by the algorithm, then ANWLS must be chosen in all subsequent iterations. For the convergence analysis, we set $\epsilon:=0$ in Algorithm \ref{alg1}. Observe that  the final iterate is Pareto critical point if Algorithm \ref{alg1} terminates; Otherwise, we analyze the resulting infinite sequence. A positive tolerance is used in the numerical
experiments.

 \item[{\rm (ii)}] Algorithm \ref{alg1} is not a straightforward extension of multiobjective optimization method from Euclidean space to manifolds.
 Our framework treats both average-type and max-type nonmonotone Wolfe line searches on Riemannian manifolds. In other words, Algorithm 1 is non-trivial even when $\mathcal{M}=\mathbb{R}^n$.
\end{enumerate}
\er

\bl\label{fcbj}
Let the sequence $\{\omega^t\}$ be generated by Algorithm \ref{alg1}, $d^t$ satisfy the sufficient descent condition, $\alpha_t$ satisfy the average-type nonmonotone line search  \eqref{nwol1}-\eqref{nwol2} with \eqref{qk}-\eqref{ave}  or max-type  nonmonotone line search
\eqref{nwol1}-\eqref{nwol2} with \eqref{maxc}. Then
  $G(\omega^t)\preceq C^t$\,\,for all\, $t\geq 0$.
\el

\proof
If $\alpha_t$ satisfies max-type nonmonotone line search, we have
 $$C^t_j=\max_{0\leq i\leq p(t)} G_j(\omega^{t-i}),\,~j\in \langle m\rangle.$$
 Then, the desired result  holds clearly. If $\alpha_t$ satisfies average-type nonmonotone line search,
 the  proof is similar to that of \cite[Lemma 1.1, p.1045]{zh04},
  which is simple to generalize from Euclidean space to Riemannian manifolds.
  The proof is completed.
  \qed

Next, we  establish the existence of a positive step
size satisfying the nonmonotone line searches in Algorithm \ref{alg1}.

\bl \label{Positive:SS}
Let the sequence $\{\omega^t\}$ be generated by Algorithm \ref{alg1}, and  $d^t$
be a descent direction for $G$ at $\omega^t$.
Assume that  there exists
$\mathcal{A}\in\mathbb R^m$ such that
	$G\bigl(R_{\omega^t}(\alpha d^t)\bigr)\succeq \mathcal{A}$
for all $\alpha\geq0$.
Then there exists $\alpha_t$ satisfying the average-type nonmonotone line search  \eqref{nwol1}-\eqref{nwol2} with \eqref{qk}-\eqref{ave}  or max-type  nonmonotone line search
\eqref{nwol1}-\eqref{nwol2} with \eqref{maxc}.
\el

\proof For simplicity, we write
$x=\omega^t$, $d=d^t$, $g_0=g(x,d)<0$, and define
\[
\phi(\alpha):=(\phi_1(\alpha),\phi_2(\alpha),\ldots,\phi_m(\alpha))^{\top},
\,\,
\alpha\geq 0,
\]
where $\phi_j(\alpha):=G_j\bigl(R_x(\alpha d)\bigr)$, $j=1,2,\ldots,m$. Then
\begin{equation}\label{abound}
	\phi(\alpha) \succeq \mathcal{A},\,\,\forall\, \alpha\geq0,
\end{equation}
because $G\bigl(R_{\omega^t}(\alpha d^t)\bigr)\succeq \mathcal{A}$.
Since for each $j=1,2,\ldots,m$, $G_j$ is continuously differentiable and $R_x$
is smooth, then $\phi_j$ is continuously differentiable and so, $\phi$ is continuously differentiable.
By the chain rule, we have
  $J\phi(\alpha)=(\phi_1'(\alpha),\phi_2'(\alpha),\ldots,\phi_m'(\alpha))^{\top}$
and
$\phi_j'(\alpha)
=\left\langle
\operatorname{grad}G_j\bigl(R_x(\alpha d)\bigr),
DR_x(\alpha d)[d]
\right\rangle_{R_x(\alpha d)}$, $j\in \langle m\rangle$.
Consequently, the function
\begin{equation}\label{hmax}
	h(\alpha)=\max_{1\leq j\leq m}\phi_j'(\alpha)
\end{equation}
is continuous on $[0,\infty)$ and
$h(0)=\max_{1\leq j\leq m}
\left\langle\operatorname{grad}G_j(x),d\right\rangle_x
=g_0$.
Choose any $\widehat\sigma\in(\delta,\sigma)$.
Since $g_0<0$ and $\widehat\sigma<1$, we have
\begin{align}\label{eq:lem3.2:0}
h(0)=g_0<\widehat\sigma g_0<0.
\end{align}

We next show that there exists $b>0$ such that $h(b)=\widehat\sigma g_0$.
Suppose, on the contrary, that
$h(\alpha)\neq\widehat\sigma g_0$ for all $\alpha>0$.
By the continuity of $h$ and the Intermediate Value Theorem, \eqref{eq:lem3.2:0} infers that
     $h(\alpha)<\widehat\sigma g_0$  for all $\alpha\geq 0$.
Thus, for every $j=1,\ldots,m$ and $\alpha\geq 0$,
$\phi_j'(\alpha)
\leq h(\alpha)
<\widehat\sigma g_0$.
By the Mean-Value Theorem, one has
\[
\phi(\alpha)
=
\phi(0)+\int_{0}^{1} \alpha J\phi(\alpha u) \,du
 \preceq
\phi (0)+\alpha  \widehat\sigma g_0 e,
\]
where $e=(1,1,\ldots,1)^{\top}\in \mathbb{R}^{m}$. The right-hand side tends to $-\infty$ as
$\alpha\to\infty$, which contradicts \eqref{abound}.
Consequently, there exists $b>0$ such that
$h(b)=\widehat\sigma g_0$.

 It follows from the continuity of $h$ that
the set
$S=\{\alpha\in[0,b]\,:\,
h(\alpha)=\widehat\sigma g_0\}$
is nonempty and compact. Let $\alpha_*:=\min_{\alpha\in S} \alpha$. Using \eqref{eq:lem3.2:0}  implies $\alpha_*>0$.
By the definition of $\alpha_*$ and continuity of $h$,
$h(\alpha)< h(\alpha_*)=\widehat\sigma g_0$ for all $\alpha\in [0,\alpha_*)$.
Moreover, we have $J\phi(\alpha_* u)\preceq h(\alpha_*) e $ for $u\in [0,1]$ and
\begin{align*}
	\phi(\alpha_*)
	=
	\phi(0)+\int_{0}^{1}\alpha_* J\phi(\alpha_* u)\,du
\preceq
	\phi(0)+\alpha_* \widehat{\sigma} g_0  e
	\preceq
	C^t+\alpha_* \widehat{\sigma} g_0  e
	\prec
	C^t+ \alpha_* \delta g_0 e,
\end{align*}
where the second inequality uses $G(\omega^t)\preceq C^t$,  the last inequality results from $\widehat{\sigma}\in(\delta,\sigma)$ and $g_0<0$.
Thus, the inequality \eqref{nwol1} holds
at $\alpha_*$.
Besides, by \eqref{hmax}, we have
\begin{align*}
\left|
g\bigl(R_x(\alpha_*d),
\mathcal T_{\alpha_*d}(d)\bigr)
\right|
=
|h(\alpha_*)|
=
\widehat\sigma|g_0|
<
\sigma|g_0|,
\end{align*}
which yields that the  inequality \eqref{nwol2} also holds at $\alpha_*$. The proof is completed.
\qed

As in \cite{n23, z17, s22}, we present the general assumptions.

\begin{Assumptions}\label{assu}~
\begin{enumerate}
   \item[$(A1).$] \label{A1} $G: \mathcal{M}\rightarrow\mathbb{R}^m$ is a continuously differentiable function with the bounded below, i.e., $G_j$ are continuously differentiable and bounded from below on $\mathcal{M}$ for all $j\in\langle m\rangle$.
   \item[$(A2).$] \label{A2} For each $j\in\langle m\rangle$, there is a constant $L_j>0$ such that
$$\|D(G_j\circ R_\omega)(a d)[d]-D(G_j\circ R_\omega)(0)[d]\|\leq L_ja\|d\|_\omega^2, \, \forall \omega \in \mathcal{M}, d\in T_\omega\mathcal{M}, a>0.$$
\end{enumerate}
\end{Assumptions}

\bl\label{cfeiz}
Let $\{ \omega^t \}$ be the sequence generated by Algorithm \ref{alg1}, and Assumption \hyperref[A1]{$(A1)$} hold. Then for all $j$, $\{ C_j^t \}$ is nonincreasing and admits a limit when $t\rightarrow \infty$.
\el

\proof
The proof is similar to that of \cite[Lemma 7]{mf19}, so it is omitted.
 The proof is completed.
\qed

\bp\label{axj}
Let the sequences $\{\omega^t\}$ and $\{d^t\}$ be generated by Algorithm \ref{alg1}, $d^t$
be a descent direction for $G$ at $\omega^t$, and Assumption \hyperref[A2]{$(A2)$} hold. Then
\begin{equation}\label{alphaj}
	\alpha_t
	\geq
	\frac{(1-\sigma)\left(-g(\omega^t,d^t)\right)}
	{L\|d^t\|_{\omega^t}^{2}},
\end{equation}
where $L=\max_{1\leq j\leq m}L_j$.
\ep

\proof Since $d^t$
is a descent direction for $G$ at $\omega^t$, then $d^t\neq 0$ and $g(\omega^t,d^t)<0$.
For each $j\in \langle m\rangle$, define
$\phi_j(\alpha)
:=
G_j\bigl(R_{\omega^t}(\alpha d^t)\bigr)$.
So, we get
\begin{align*}
	\phi_j'(\alpha_t)
	=
	D(G_j\circ R_{\omega^t})(\alpha_t d^t)[d^t]
	=
	\left\langle
	\operatorname{grad}G_j
	\bigl(R_{\omega^t}(\alpha_t d^t)\bigr),
	\mathcal T_{\alpha_t d^t}(d^t)
	\right\rangle_{R_{\omega^t}(\alpha_t d^t)}.
  \end{align*}
By Definition \ref{retr}, we have
$\phi_j'(0)
=
D(G_j\circ R_{\omega^t})(0)[d^t]
=
\left\langle
\operatorname{grad}G_j(\omega^t),d^t
\right\rangle_{\omega^t}$.
Consequently, one has
\begin{align*}
\max_{1\leq j\leq m}\phi_j'(\alpha_t)
=
g\bigl(
R_{\omega^t}(\alpha_t d^t),
\mathcal T_{\alpha_t d^t}(d^t)
\bigr),\,\,\,\mbox{and}\,\,\,
  \max_{1\leq j\leq m}\phi_j'(0)
    =g(\omega^t,d^t).
\end{align*}
By Assumption \hyperref[A2]{$(A2)$},
we obtain
\[
\begin{aligned}
	\left|
	g\bigl(
	R_{\omega^t}(\alpha_t d^t),
	\mathcal T_{\alpha_t d^t}(d^t)
	\bigr)
	-g(\omega^t,d^t)
	\right|
	&=\left|
	\max_{1\leq j\leq m}\phi_j'(\alpha_t)
	-
	\max_{1\leq j\leq m}\phi_j'(0)
	\right|\\
	&\leq
	\max_{1\leq j\leq m}
	\left|\phi_j'(\alpha_t)-\phi_j'(0)\right|\\
	&\leq
	L\alpha_t\|d^t\|_{\omega^t}^{2}.
\end{aligned}
\]

Besides, the strong Wolfe curvature
condition implies
\[
\begin{aligned}
	g\bigl(
	R_{\omega^t}(\alpha_t d^t),
	\mathcal T_{\alpha_t d^t}(d^t)
	\bigr)
	\geq
	-\sigma\left|g(\omega^t,d^t)\right|
	=
	\sigma g(\omega^t,d^t),
\end{aligned}
\]
where the equality follows from
$g(\omega^t,d^t)<0$.
Therefore, one has
\begin{align*}
	0
< (1-\sigma)\left(-g(\omega^t,d^t)\right)
\leq
	g\bigl(
	R_{\omega^t}(\alpha_t d^t),
	\mathcal T_{\alpha_t d^t}(d^t)
	\bigr)
	-g(\omega^t,d^t)
\leq L\alpha_t\|d^t\|_{\omega^t}^{2}.
\end{align*}
It therefore implies that \eqref{alphaj} holds.  The proof is completed.
  \qed

We next propose a sufficient condition for the conjugate parameter $\beta_t$ to ensure the sufficient descent property \eqref{sd} of $d^t$.

\bl\label{bate}
Let the sequence $\{\beta_t\}$ be generated by Algorithm \ref{alg1} and satisfy the property:
\begin{equation}
\beta_t \in\left\{
\begin{array}{ll}
[0,\infty), & \rm{if} ~ g(\omega^t,\mathcal{T}_{\alpha_{t-1}d^{t-1}}(d^{t-1}))\leq0, \\
\left[0, -{\xi g(\omega^t,s(\omega^t))} / {g(\omega^t, \mathcal{T}_{\alpha_{t-1}d^{t-1}}(d^{t-1}))}\right], & \rm{if} ~ g(\omega^t,\mathcal{T}_{\alpha_{t-1}d^{t-1}}(d^{t-1}))>0,
\end{array}
\right.\label{bxj}
\end{equation}
where $\xi\in(0,1)$. Then for $t\geq0$, $d^t$ satisfies the sufficient descent condition \eqref{sd} with $c=1-\xi$.
\el

\proof
If $t=0$, according to Algorithm \ref{alg1}, $d^0=s(\omega^0)$, then \eqref{sd} is clearly valid.

If $t\geq1$, by $d^t=s(\omega^t)+\beta_t \mathcal{T}_{\alpha_{t-1}d^{t-1}}(d^{t-1})$, we have
\begin{equation}\label{xj1}
\langle {\rm grad}G_j(\omega^t), d^t \rangle_{\omega^t}=\langle {\rm grad}G_j(\omega^t), s(\omega^t) \rangle_{\omega^t}+ \beta_t \langle {\rm grad}G_j(\omega^t), \mathcal{T}_{\alpha_{t-1}d^{t-1}}(d^{t-1}) \rangle_{\omega^t},~\forall\, j\in \langle m\rangle.
\end{equation}
If $g(\omega^t,\mathcal{T}_{\alpha_{t-1}d^{t-1}}(d^{t-1}))\leq0$, then $\beta_t\geq 0$ and
\begin{align*}
\langle {\rm grad}G_j(\omega^t), \mathcal{T}_{\alpha_{t-1}d^{t-1}}(d^{t-1}) \rangle_{\omega^t} \leq g(\omega^t,\mathcal{T}_{\alpha_{t-1}d^{t-1}}(d^{t-1}))\leq0,\,\, \forall\, j\in \langle m\rangle.
\end{align*}
Combined with \eqref{xj1}, we obtain
\begin{align}\label{suff:descent:cond:1}
\langle {\rm grad}G_j(\omega^t), d^t \rangle_{\omega^t}\leq \langle {\rm grad}G_j(\omega^t), s(\omega^t) \rangle_{\omega^t}\leq g(\omega^t,s(\omega^t)),~\forall\, j\in \langle m\rangle.
\end{align}
If $g(\omega^t,\mathcal{T}_{\alpha_{t-1}d^{t-1}}(d^{t-1}))>0$,
then \eqref{bxj} and \eqref{xj1} imply that
\begin{align}\label{suff:descent:cond:2}
\langle {\rm grad}G_j(\omega^t), d^t \rangle_{\omega^t}
&\leq \langle {\rm grad}G_j(\omega^t), s(\omega^t) \rangle_{\omega^t} - \xi g(\omega^t,s(\omega^t)) \nonumber\\
&\leq (1-\xi)g(\omega^t,s(\omega^t)),~\forall\, j\in \langle m\rangle.
\end{align}
Consequently, \eqref{suff:descent:cond:1} and \eqref{suff:descent:cond:2} show that
    $g(\omega^t,d^t)\leq c g(\omega^t,s(\omega^t))$,
where the inequality follows from $c=1-\xi >0 $ and $g(\omega^t,s(\omega^t))<0$ since $\omega^t$ is not a Pareto critical point.
  The proof is completed. \qed

\subsection{Convergence of Algorithm \ref{alg1} with ANWLS}
In this subsection, we  provide a concrete proof of convergence for Algorithm \ref{alg1} with the average-type nonmonotone line search \eqref{nwol1}-\eqref{ave}.

To analyze the convergence, we introduce
the following assumption on the search directions.
Similar conditions have been considered
in \cite{zh04,mf19,d02,g86}.

\begin{Assumption}
	$(A3).$ \label{A3} There exists a constant $\bar c>0$ such that  for all $t$,
	\begin{equation}\label{ds}
		\|d^t\|_{\omega^t}
		\leq
		\bar c\|s(\omega^t)\|_{\omega^t}.
	\end{equation}
\end{Assumption}

If $\mathcal{M}=\mathbb{R}^n$, \eqref{ds} is similar to Assumption $5$ in \cite{mf19}. If $\mathcal{M}=\mathbb{R}^n$ and $m=1$, then \eqref{ds} reduces to $|d^t|\leq \bar{c} |\nabla G(\omega^t)|$. This condition coincides with the direction assumption in \cite{zh04}, condition (17) in \cite{d02}, and condition (3) in \cite{g86}. In Section~\ref{secsp}, we provide a concrete example that
verifies Assumption \hyperref[A3]{$(A3)$}; see Example~\ref{direction-example:3}.

We now present the convergence of Algorithm \ref{alg1} with average-type nonmonotone Wolfe line search.

\bt \label{th0}
Assume that the sequence $\{\omega^t\}$ is generated by Algorithm \ref{alg1} with average-type nonmonotone Wolfe line search conditions \eqref{nwol1}-\eqref{ave}, $\beta_t$ is defined by \eqref{bxj},  and Assumptions \hyperref[A1]{$(A1)$}-\hyperref[A3]{$(A3)$} hold. Then it holds that
$\lim\limits_{t\to\infty}
\|s(\omega^t)\|_{\omega^t}=0.$
\et

\proof
By Lemma~\ref{bate}, the conjugate parameter condition
\eqref{bxj} implies the sufficient descent condition
\eqref{sd} with a constant $c=1-\xi>0$.
Consequently, the property of the steepest descent direction
gives
\begin{equation}\label{eq:th0-descent-estimate}
	\begin{aligned}
		-g(\omega^t,d^t)
		\geq
		c\left(-g(\omega^t,s(\omega^t))\right)
		\geq
		\frac{c}{2}
		\|s(\omega^t)\|_{\omega^t}^{2}\geq0.
	\end{aligned}
\end{equation}
By Proposition~\ref{axj}, we have
$$
\alpha_t
\geq
\frac{(1-\sigma)\left(-g(\omega^t,d^t)\right)}
{L\|d^t\|_{\omega^t}^{2}},
\qquad
L=\max_{1\leq j\leq m}L_j.
$$
Combining \eqref{eq:th0-descent-estimate}
with \eqref{ds}, we obtain
\begin{equation}\label{eq:th0-uniform-step-bound}
	\begin{aligned}
		\alpha_t
		\geq
		\frac{(1-\sigma)c
			\|s(\omega^t)\|_{\omega^t}^{2}}
		{2L\|d^t\|_{\omega^t}^{2}}
		\geq
		\frac{(1-\sigma)c
			\|s(\omega^t)\|_{\omega^t}^{2}}
		{2L\bar c^2
			\|s(\omega^t)\|_{\omega^t}^{2}}
		=
		\frac{(1-\sigma)c}{2L\bar c^2}
		=\underline\alpha>0.
	\end{aligned}
\end{equation}
It follows from \eqref{qk} that $ \frac{1}{q_{t+1}}> 1- \eta>0 $.
Using \eqref{nwol1}, \eqref{ave}, \eqref{eq:th0-descent-estimate} and
\eqref{eq:th0-uniform-step-bound},  we obtain
\begin{equation}\label{eq:th0-reference-decrease}
	\begin{aligned}
		C^t-C^{t+1}
		&\succeq
		\frac{\delta\alpha_t\left(-g(\omega^t,d^t)\right)}{q_{t+1}}e\\
		&\succeq
		\frac{\delta(1-\eta)\underline\alpha c}{2}
		\|s(\omega^t)\|_{\omega^t}^{2}e\\
		&=
		\frac{\delta(1-\eta)(1-\sigma)c^2}
		{4L\bar c^2}
		\|s(\omega^t)\|_{\omega^t}^{2}e.
	\end{aligned}
\end{equation}
Set
  $\gamma:=
  \frac{\delta(1-\eta)(1-\sigma)c^2}
  {4L\bar c^2}>0$.
From Lemma~\ref{cfeiz}, we conclude that
    $	\lim\limits_{t\rightarrow\infty} (C_j^t-C_j^{t+1})=0$.
Therefore the desired result holds.  The proof is completed.
 \qed

\br
The proof of Theorem~\ref{th0} uses the decrease of the
average-type reference values together with the
step-size lower bound.
It therefore does not rely on a Zoutendijk-type  condition,
 in contrast to the analysis
in~\cite{n23}.
\er

\subsection{Convergence of Algorithm \ref{alg1} with MNWLS}

In this subsection, we  provide a concrete proof of convergence for Algorithm \ref{alg1} with the max-type nonmonotone line search conditions
\eqref{nwol1}-\eqref{nwol2} with \eqref{maxc}.

We next present a proposition that  supports the convergence analysis of the max-type nonmonotone conjugate gradient method.

\bp\label{wq}
Let the sequence $\{\omega^t\}$ be generated by
Algorithm~\ref{alg1} with the max-type nonmonotone
Wolfe line search conditions
\eqref{nwol1}--\eqref{nwol2} with \eqref{maxc}.
Suppose that $\beta_t$ satisfies \eqref{bxj} and
Assumption~\hyperref[A1]{$(A1)$} holds.
Set $M:=P+1$. Then
\begin{equation}\label{sum:324}
	\sum_{i\geq1}
	\min_{\zeta=0,1,\ldots,M-1}
	\left\{
	-\alpha_{iM+\zeta}
	g\left(\omega^{iM+\zeta},d^{iM+\zeta}\right)
	\right\}
	<+\infty.
\end{equation}
\ep

\proof
For $i\geq0$ and $j\in\langle m\rangle$, set
\begin{equation}\label{fij}
	G_j^i
	:=
	\max_{1\leq r\leq M}
	G_j\left(\omega^{iM+r}\right).
\end{equation}
Since $\beta_t$ satisfies \eqref{bxj}, the search
directions satisfy the sufficient descent condition.
In particular, we have
\[
g(\omega^t,d^t)\leq0.
\]

Fix $i\geq1$ and $j\in\langle m\rangle$.
We prove by induction that
\begin{equation}\label{f_p}
	G_j\left(\omega^{iM+\zeta}\right)
	\leq
	G_j^{i-1}
	+
	\delta\alpha_{iM+\zeta-1}
	g\left(
	\omega^{iM+\zeta-1},
	d^{iM+\zeta-1}
	\right)
\end{equation}
holds for every $\zeta\in\{1,\ldots,M\}$.

For $\zeta=1$, since $P=M-1$, \eqref{maxc} shows that
  $C_j^{iM}= \max_{(i-1)M+1\leq k\leq iM} G_j(\omega^k)=G_j^{i-1}$.
It therefore follows from  \eqref{nwol1} that
\[
G_j(\omega^{iM+1})
\leq
G_j^{i-1}
+
\delta\alpha_{iM}g(\omega^{iM},d^{iM}),
\]
which proves \eqref{f_p} for $\zeta=1$.

Now let $\zeta\in\{2,\ldots,M\}$ and assume that
\eqref{f_p} holds for all $r\in\{1,\ldots,\zeta-1\}$.
The descent property implies that
 $G_j(\omega^{iM+r}) \leq G_j^{i-1}$,
 $r=1,\ldots,\zeta-1$.
So, one has
\[
C_j^{iM+\zeta-1}
=
\max_{(i-1)M+\zeta\leq k\leq iM+\zeta-1}
G_j(\omega^k),
\]
and
   $C_j^{iM+\zeta-1}\leq G_j^{i-1}$.
Using \eqref{nwol1} again, we obtain
\[
\begin{aligned}
	G_j(\omega^{iM+\zeta})
	&\leq
	C_j^{iM+\zeta-1}
	+
	\delta\alpha_{iM+\zeta-1}
	g\left(
	\omega^{iM+\zeta-1},
	d^{iM+\zeta-1}
	\right)\\
	&\leq
	G_j^{i-1}
	+
	\delta\alpha_{iM+\zeta-1}
	g\left(
	\omega^{iM+\zeta-1},
	d^{iM+\zeta-1}
	\right).
\end{aligned}
\]
This completes the induction.

Define
 $b_i:= \min_{0\leq\zeta\leq M-1} \left\{-\alpha_{iM+\zeta}
 g\left(\omega^{iM+\zeta},d^{iM+\zeta}\right) \right\}$.
Then $b_i\geq0$.
Taking the maximum over $\zeta=1,\ldots,M$ in
\eqref{f_p}, and using \eqref{fij}, yields
\begin{align*}
	G_j^i
	\leq
	G_j^{i-1}
	+
	\delta
	\max_{0\leq\zeta\leq M-1}
	\left\{
	\alpha_{iM+\zeta}
	g\left(\omega^{iM+\zeta},d^{iM+\zeta}\right)
	\right\}
	=G_j^{i-1}-\delta b_i.
\end{align*}
Consequently, for every integer $N\geq1$,
\[
\delta\sum_{i=1}^{N}b_i
\leq
\sum_{i=1}^{N}(G_j^{i-1}-G_j^i)
=
G_j^0-G_j^N.
\]
By Assumption~\hyperref[A1]{$(A1)$}, there exists
$\mathcal G_j\in\mathbb R$ such that
$\mathcal G_j\leq G_j(\omega^t)$ for all $t$.
Thus,
\[
\sum_{i=1}^{N}b_i
\leq
\frac{G_j^0-G_j^N}{\delta}
\leq
\frac{G_j^0-\mathcal G_j}{\delta}
<+\infty.
\]
Since $b_i\geq0$, then \eqref{sum:324} holds by letting $N\to\infty$.
The proof is completed.
\qed

The following theorem establishes the convergence of Algorithm \ref{alg1} with max-type nonmonotone Wolfe line search.

\bt \label{th00}
Assume that the sequence $\{\omega^t\}$ is generated by Algorithm \ref{alg1} with max-type nonmonotone Wolfe line search conditions
\eqref{nwol1}-\eqref{nwol2} with \eqref{maxc},
$\beta_t$ is defined by \eqref{bxj},  and Assumptions \hyperref[A1]{$(A1)$}-\hyperref[A3]{$(A3)$} hold.
 Then it holds that $\liminf_{t\rightarrow\infty} \|s(\omega^t) \|_{\omega^t}=0.$
\et

\proof
We prove the result by contradiction.
Suppose that
 $\liminf_{t\to\infty}
\|s(\omega^t)\|_{\omega^t}>0$.
Then there exist a constant $\gamma>0$ and an
integer $t_0\geq0$ such that
\begin{equation}\label{eq:max-residual-lower-bound}
	\|s(\omega^t)\|_{\omega^t}\geq\gamma,
	\,\, t\geq t_0.
\end{equation}
Since $\beta_t$ satisfies \eqref{bxj},
Lemma~\ref{bate} implies that the search directions
satisfy \eqref{sd} with a constant $c=1-\xi>0$.
Using the property of the steepest descent direction,
we obtain
\begin{align}\label{eq:max-descent-estimate}
		-g(\omega^t,d^t)
		\geq
		c\left(-g(\omega^t,s(\omega^t))\right)
		\geq
		\frac{c}{2}
		\|s(\omega^t)\|_{\omega^t}^{2}.
\end{align}
By Proposition~\ref{axj}, the accepted step size
satisfies
\[
\alpha_t
\geq
\frac{(1-\sigma)\left(-g(\omega^t,d^t)\right)}
{L\|d^t\|_{\omega^t}^{2}},
\qquad
L=\max_{1\leq j\leq m}L_j.
\]
Multiplying by $-g(\omega^t,d^t)>0$ gives
\[
-\alpha_tg(\omega^t,d^t)
\geq
\frac{(1-\sigma)\left( g(\omega^t,d^t) \right)^2}
{L\|d^t\|_{\omega^t}^{2}}.
\]
Combining this inequality with
\eqref{eq:max-descent-estimate} and \eqref{ds},
we deduce that
\[
\begin{aligned}
	-\alpha_tg(\omega^t,d^t)
	\geq
	\frac{(1-\sigma)c^2
		\|s(\omega^t)\|_{\omega^t}^{4}}
	{4L\|d^t\|_{\omega^t}^{2}}
\geq
	\frac{(1-\sigma)c^2
		\|s(\omega^t)\|_{\omega^t}^{4}}
	{4L\bar c^2
		\|s(\omega^t)\|_{\omega^t}^{2}}
	=
	\frac{(1-\sigma)c^2}{4L\bar c^2}
	\|s(\omega^t)\|_{\omega^t}^{2}.
\end{aligned}
\]
By \eqref{eq:max-residual-lower-bound}, it follows that
\begin{equation}\label{eq:max-positive-decrease}
	-\alpha_tg(\omega^t,d^t)
	\geq
	\frac{(1-\sigma)c^2\gamma^2}{4L\bar c^2}
	=:b_0>0,
	\qquad t\geq t_0.
\end{equation}

Taking $M:=P+1$, and choose an integer $i_0$ such that
$i_0M\geq t_0$.
For every $i\geq i_0$ and
$\zeta\in\{0,\ldots,P\}$, we have
$iM+\zeta\geq t_0$.
Therefore, \eqref{eq:max-positive-decrease} yields
\[
\min_{\zeta=0,\ldots,P}
\left\{
-\alpha_{iM+\zeta}
g\bigl(\omega^{iM+\zeta},d^{iM+\zeta}\bigr)
\right\}
\geq b_0.
\]
Consequently, for every $N\geq i_0$,
\begin{align*}
	\sum_{i=i_0}^{N}
	\min_{\zeta=0,\ldots,P}
	\left\{
	-\alpha_{iM+\zeta}
	g\bigl(\omega^{iM+\zeta},d^{iM+\zeta}\bigr)
	\right\}
	\geq
	(N-i_0+1)b_0.
\end{align*}
Letting $N\to\infty$, we obtain
\[
\sum_{i=i_0}^{\infty}
\min_{\zeta=0,\ldots,P}
\left\{
-\alpha_{iM+\zeta}
g\bigl(\omega^{iM+\zeta},d^{iM+\zeta}\bigr)
\right\}
=\infty.
\]
This contradicts Proposition~\ref{wq}. Therefore the desired result is true. The proof is completed.
 \qed

\section{Linear convergence rate of Algorithm \ref{alg1} with ANWLS}\label{secra}
In this section, we establish the linear convergence rate of Algorithm \ref{alg1} with average-type nonmonotone line search under suitable assumptions. To this end, we first introduce an important lemma.

\bl\label{ratelem}
Let the sequence $\{\omega^t\}$ be generated by Algorithm \ref{alg1} with average-type nonmonotone Wolfe line search conditions \eqref{nwol1}-\eqref{ave}, $\beta_t$ be defined by \eqref{bxj},  and Assumptions \hyperref[A2]{$(A2)$}-\hyperref[A3]{$(A3)$} hold.
Then, for any $t\geq0$,  the following relation
\begin{equation}\label{ratelem1}
G(\omega^{t+1})\preceq C^t-\ell \|s(\omega^t)\|_{\omega^t}^2 e
\end{equation}
holds, where $\ell:=\frac{\delta(1-\sigma)c^2}{4L\bar c^2}>0$.
\el

\proof
From Proposition \ref{axj}, we have
\begin{equation*}
	\alpha_t
	\geq
	\frac{(\sigma-1)g(\omega^t,d^t)}
	{L\|d^t\|_{\omega^t}^{2}}.
\end{equation*}
 By the average-type nonmonotone line search condition \eqref{nwol1},  one has
\begin{align}
G(R_{\omega^t}(\alpha_td^t))&\,\,\preceq C^t+\delta \alpha_tg(\omega^t,d^t) e\notag\\
&\,\,\preceq C^t+\frac{\delta(\sigma-1)}{L}\frac{g^2(\omega^t,d^t)}{\|d^t\|_{\omega^t}^2} e \notag\\
&\,\,\overset{(\star)}{\preceq} C^t+\frac{\delta(\sigma-1)}{L}\frac{c^2g^2(\omega^t,s(\omega^t))}{\|d^t\|_{\omega^t}^2}e \notag\\
&\,\overset{(\star\star)}{\preceq} C^t+ \frac{\delta(\sigma-1)}{L}\frac{c^2g^2(\omega^t,s(\omega^t))}{\bar{c}^2\|s(\omega^t)\|_{\omega^t}^2} e\notag\\
&\overset{(\star\star\star)}{\preceq} C^t+ \frac{\delta(\sigma-1)}{4L}\frac{c^2\|s(\omega^t)\|_{\omega^t}^4}{\bar{c}^2\|s(\omega^t)\|_{\omega^t}^2} e \notag\\
&\,\,\,= C^t- \frac{\delta(1-\sigma)c^2}{4\bar{c}^2L}\|s(\omega^t)\|_{\omega^t}^2 e,\label{ratelem3}
\end{align}
where $(\star)$ follows from the sufficient descent condition of $d^t$, $(\star\star)$ results from Assumption~\hyperref[A3]{$(A3)$}, and $(\star\star\star)$ from~\eqref{neg:1}.
It therefore yields that \eqref{ratelem1} holds with
$\ell:=\frac{\delta(1-\sigma)c^2}{4L\bar c^2}>0$.
The proof is completed.\qed

We next introduce the vector Polyak-{\L}ojasiewicz inequality on Riemannian Manifolds, which is useful to establish the linear convergence rate of Algorithm \ref{alg1} with average-type nonmonotone Wolfe line search.

\begin{Assumption}
$(A4).$ \label{A4} Let $\bar{\omega}$ be a Pareto critical point, $e=(1,1, \ldots ,1)^{\top} \in \mathbb{R}^m$, there exist $\kappa>0$ such that
    $ G(\omega^t)-G(\bar{\omega})\preceq \frac{1}{2\kappa}\|s(\omega^t)\|_{\omega^t}^2e,~\forall\, t\geq0$.
\end{Assumption}

\br
If $\mathcal{M}=\mathbb{R}^n$ and $m=1$, then Assumption \hyperref[A4]{$(A4)$} reduces to
\[
\kappa\bigl(G(\omega^t)-G(\bar\omega)\bigr)
\leq
\frac12\|\nabla G(\omega^t)\|^2,
\,\, \forall\,t\geq0.
\]
This is a Polyak-{\L}ojasiewicz-type inequality along
the generated sequence. When $\bar\omega$ is a global
minimizer, it is the restriction of the classical
Polyak-{\L}ojasiewicz condition \cite{p63}
to the generated sequence.
\er

Now we present  the linear convergence rate of Algorithm \ref{alg1} with average-type nonmonotone Wolfe line search.

\bt\label{rateth}
Let
$\bar{\omega}$ be an accumulation point of the sequence $\{\omega^t\}$ generated by Algorithm~\ref{alg1}
with the average-type nonmonotone Wolfe line search
conditions \eqref{nwol1}--\eqref{ave}.
Assume that $\beta_t$ is defined by \eqref{bxj}
and that Assumptions
\hyperref[A1]{$(A1)$}--\hyperref[A4]{$(A4)$} hold.
Then $\bar{\omega}$ is a Pareto critical point of problem \eqref{mop2} and there exists $\lambda\in(0,1)$ such that
  $C^{t+2}-G(\bar\omega) \preceq \lambda\bigl[ C^t -G(\bar\omega)\bigr]$,
\begin{equation}\label{ratelem4}
	G(\omega^t)-G(\bar\omega)
	\preceq
	\lambda^{\lfloor t/2\rfloor}
	\bigl[ G(\omega^0) -G(\bar\omega) \bigr], \,\, \forall\, t\geq0,
\end{equation}
and
\begin{align*}
\|G(\omega^t)-G(\bar{\omega})\|
\leq
\chi\lambda^{\lfloor (t-1)/2\rfloor}
\|G(\omega^0)-G(\bar{\omega})\|,\,\,\forall\,t\geq1,
\end{align*}
where $\lfloor t/2\rfloor$ denotes the largest integer
not exceeding $t/2$ and
$\chi:=\max\{1,\eta/(1-\eta)\}$.
\et

\proof
Since $\bar{\omega}$ is an accumulation point of the sequence $\{\omega^t\}$, then Lemma \ref{bj} and Theorem \ref{th0} yield that
$$\|s(\bar{\omega})\|_{\bar{\omega}}=\lim\limits_{t\to\infty}
\|s(\omega^t)\|_{\omega^t}=0.$$
So, $s(\bar{\omega})=0$, which implies that $\bar{\omega}$ is a Pareto critical point of \eqref{mop2}.
It follows from Lemma \ref{cfeiz} that  for each $j$, $\{ C_j^t \}$ is nonincreasing and admits a limit when $t\rightarrow \infty$.
Let $C_{j}^{\ast}$ be the limit of $\{ C_j^t \}$.
Set $C^{\ast}:=(C_{1}^{\ast},C_{2}^{\ast},\ldots, C_{m}^{\ast})^{\top}$.
Then  $C^{\ast}\preceq C^t$ for all $t\geq 0$ and $C^t\rightarrow C^{\ast}$ as $t\rightarrow \infty$.
In turn,  Lemma \ref{fcbj} infers that
  $G(\omega^t)\preceq C^t$\,\,for all\, $t\geq 0$. So, we have
  \begin{equation}\label{assumegc}
   G(\bar{\omega})\preceq C^{\ast}\preceq C^t,\,\, \forall\, t\geq 0 .
\end{equation}
Set $D_t:=(D_t^1,D_t^2,\ldots, D_t^m)^{\top}= G(\omega^t)-G(\bar\omega)$
and
 $ E_t:=(E_t^1,E_t^2,\ldots, E_t^m)^{\top} =C^t-G(\bar\omega)$, where
  $D_t^j:=G_j(\omega^t)-G_j(\bar\omega)$
and
 $ E_t^j:=C_j^t-G_j(\bar\omega)$ for all $j\in\{1,2,\ldots,m\}$.
Using \eqref{assumegc} implies that $E_t\succeq0$ for all $t\geq0$.
By Lemmas~\ref{fcbj} and \ref{cfeiz}, we have
\begin{equation}\label{rate:error-order}
	 D_t \preceq E_t,
	\,\,\,
	E_{t+1} \preceq E_t.
\end{equation}
Together with \eqref{ave} yields that
\begin{equation}\label{rate:average}
	q_{t+1}E_{t+1}
	=
	\eta q_t E_t +D_{t+1},
	\quad
	q_{t+1}=\eta q_t+1.
\end{equation}
Moreover, Lemma~\ref{ratelem} shows that
  $D_{t+1} \preceq E_t-\ell\|s(\omega^t)\|_{\omega^t}^{2} e$.
Combined with \eqref{rate:average},
we obtain
\begin{equation*}
q_{t+1}E_{t+1}
=
\eta q_t E_t +D_{t+1}
\preceq
 \eta q_t E_t +E_t-\ell\|s(\omega^t)\|_{\omega^t}^{2} e
 = q_{t+1} E_t  -\ell\|s(\omega^t)\|_{\omega^t}^{2} e,
\end{equation*}
i.e.,
\begin{equation}\label{rate:reference-decrease}
	E_{t+1}
	\preceq
	E_t -
	\frac{\ell}{q_{t+1}}
	\|s(\omega^t)\|_{\omega^t}^{2} e.
\end{equation}
In turn,  Assumption  \hyperref[A4]{$(A4)$} implies that
 $\|s(\omega^t)\|_{\omega^t}^{2} e \succeq 2\kappa D_t.$
Let
$\theta:=\min\{2\kappa\ell,1/2\}$. Then
\eqref{rate:reference-decrease} implies
\begin{equation}\label{rate:gap-decrease}
	E_{t+1}
	\preceq
	E_t-\frac{\theta}{q_{t+1}}D_t.
\end{equation}

For $t\geq1$, applying \eqref{rate:average}
at iteration $t-1$ gives that
    $D_t = q_t E_t-\eta q_{t-1}E_{t-1}$.
Substituting it into \eqref{rate:gap-decrease}, we get
\begin{equation}\label{rate:recurrence}
	E_{t+1}
	\preceq
	\left(1-\frac{\theta q_t}{q_{t+1}}\right)E_t
	+
	\frac{\theta\eta q_{t-1}}{q_{t+1}}E_{t-1}.
\end{equation}
Since $q_0=1$ and $0<\eta<1$, then
\begin{equation}\label{q_bound}
q_t=\sum_{r=0}^{t}\eta^r,
\,\,\,
1\leq q_t\leq q_{t+1}\leq\frac{1}{1-\eta}.
\end{equation}
Then
     $1-\frac{\theta q_t}{q_{t+1}} \geq1-\theta\geq\frac12>0$.
According to $E_t\preceq E_{t-1}$ and
$q_t-\eta q_{t-1}=1$, we obtain
\begin{align}\label{E:eq1}
	E_{t+1}
	&\preceq
	\left(
	1-\frac{\theta q_t}{q_{t+1}}
	+\frac{\theta\eta q_{t-1}}{q_{t+1}}
	\right)E_{t-1} \nonumber\\
	&=
	\left(1-\frac{\theta}{q_{t+1}}\right)E_{t-1} \nonumber\\
	&\preceq
	[1-\theta(1-\eta)]E_{t-1},
\end{align}
where the last inequality follows from
\eqref{q_bound} and $E_{t-1}\succeq 0$.
Set $\lambda:=1-\theta(1-\eta)$.
Due to $0<\theta\leq 1/2$ and $0<\eta<1$,
we have $\lambda \in (1/2,1)$.
Replacing $t$ by $t+1$ in \eqref{E:eq1}, one has
\begin{equation}\label{rate:two-step}
	E_{t+2}\preceq\lambda E_t,\,\,\, t\geq0,
\end{equation}
i.e., $C^{t+2}-G(\bar\omega) \preceq \lambda\bigl[C^t-G(\bar\omega)\bigr]$ for all $t\geq0$. Iterating \eqref{rate:two-step} separately over the
even and odd indices, and using $E_1\preceq E_0$,
we obtain
\begin{align*}
E_{2t}\preceq \lambda^t E_0,
\,\,\,
E_{2t+1}\preceq \lambda^t E_1
\preceq\lambda^t E_0,
\,\, t\geq0.
\end{align*}
It therefore yields that
 $E_t\preceq\lambda^{\lfloor t/2\rfloor} E_0, \,\, t\geq0$.
This together with Lemma \ref{fcbj} and
$C^0=G(\omega^0)$ shows that \eqref{ratelem4} holds.

In particular, for $t\geq1$, it follows from
\eqref{rate:average} that
$D_t=q_tE_t-\eta q_{t-1}E_{t-1}$.
Taking into account that $E_t\succeq0$,
\eqref{rate:error-order} and \eqref{q_bound},
we obtain
\begin{align*}
-\frac{\eta}{1-\eta}E_{t-1}
\preceq
-\eta q_{t-1}E_{t-1}
\preceq D_t
\preceq E_t
\preceq E_{t-1}.
\end{align*}
Let $\chi:=\max\{1,\eta/(1-\eta)\}$.
Then
  $\|D_t\| \leq \chi\|E_{t-1}\| \leq \chi\lambda^{\lfloor(t-1)/2\rfloor}\|E_0\|$.
Recalling the definitions of $D_t$ and $E_0$,
we have
\begin{align*}
\|G(\omega^t)-G(\bar{\omega})\|
\leq
\chi\lambda^{\lfloor(t-1)/2\rfloor}
\|G(\omega^0)-G(\bar{\omega})\|.
\end{align*}
The proof is completed.
\qed

\br
The linear convergence factor $\lambda$ in Theorem~\ref{rateth}
can be explicitly expressed as
$$\lambda=1-(1-\eta)
\min\left\{
\frac{\kappa\delta(1-\sigma)c^2}{2L\bar{c}^2},
\frac{1}{2}
\right\}.
$$
Hence, the convergence rate depends on the line search
parameters $\delta$ and $\sigma$, the averaging parameter $\eta$, the sufficient descent constant $c$, the constant $L$, the direction bound constant $\bar{c}$, and the constant $\kappa$ in Assumption~\hyperref[A4]{$(A4)$}. These quantities describe the interaction between the line search, the generated directions, and the objective functions. In particular, a smaller value of $\lambda$ indicates a faster theoretical convergence rate. It is worth noting that this theoretical bound may be conservative compared with the convergence rate observed in practice.
It should be emphasized that Assumption~\hyperref[A4]{$(A4)$} is not universally satisfied in multiobjective
optimization. Rather, it serves as a sufficient condition for establishing a linear convergence rate by
relating the componentwise objective-value errors to the squared norm of the multiobjective steepest
descent direction.
Besides, the existence of accumulation points of the  sequence $\{\omega^t\}$ can be guaranteed under the conventional bounded-level-set assumption or coercivity as well as strong convexity on the objective function.
\er

\section{Special cases}\label{secsp}

According to Section \ref{sec_alg}, Algorithm \ref{alg1} with the sufficient descent property can guarantee its global convergence under some mild conditions.
In this section, we present a novel conjugate parameter by combining Conjugate-Descent (CD) conjugate parameter and Dai-Yuan (DY) conjugate parameter,
and show that
the search directions generated by Algorithm \ref{alg1}  with the new conjugate parameter, CD and DY conjugate parameters are proved to satisfy the sufficient descent property. As special cases, we derive the convergence results of the proposed nonmonotone methods with the three conjugate parameters.

Now, we present the following CD, DY conjugate parameters on Riemannian manifolds:
\begin{align*}
\beta_t^{R-CD}:=\frac{g(\omega^t,s(\omega^t))}{g(\omega^{t-1},d^{t-1})},
\end{align*}
and
\begin{align*}
\beta_t^{R-DY}:=\frac{-g(\omega^t,s(\omega^t))}{g(\omega^t,\mathcal{T}_{\alpha_{t-1}d^{t-1}}(d^{t-1}))-g(\omega^{t-1},d^{t-1})}.
\end{align*}

The CD conjugate parameter is simple but often numerically less efficient than DY conjugate parameter\cite{lp18}, likely due to its use of less iterative information. However, the DY conjugate parameter is strongly dependent on the step size line search.
To enhance algorithmic efficiency, we aim to leverage the available information more comprehensively and achieve an appropriate reduction in the conjugate parameter. For this, we introduce the following new hybrid conjugate parameter:
\begin{align*}
 \beta_t^{R-CDY}
 :=\frac{-g(\omega^t,s(\omega^t))}{\max\{g(\omega^t,\mathcal{T}_{\alpha_{t-1}d^{t-1}}(d^{t-1}))-g(\omega^{t-1},d^{t-1}),-g(\omega^{t-1},d^{t-1})\}}.
\end{align*}

We next present  Example \ref{exambeta} to show that the new conjugate parameter $\beta_t^{R-CDY}$
is different from the parameters $\beta_t^{R-CD}$ and $\beta_t^{R-DY}$.

\begin{example}\label{exambeta}
Let $A_1, A_2 \in \mathbb{R}^{3\times 3}$ be the randomly generated symmetric matrices. Consider the following optimization problem:
\begin{align*}
&\min G(\omega):=\left(\omega^{\top}A_1\omega,\omega^{\top}A_2\omega \right)^{\top},\\
&{\rm s.t.} \,\,\,\omega^{\top}\omega=1,\,\,  \omega\in \mathbb{R}^3,
\end{align*}
where $A_1=\left[\begin{array}{lll}
   0.1129 & 1.6136 & -0.5195\\
   1.6136 & -1.1667 & -1.4738 \\
   -0.5195 & -1.4738 & -0.4336 \\
  \end{array}\right]$,
  $A_2=\left[\begin{array}{lll}
   -0.1685 & 0.0854 & 0.8822\\
   0.0854 & 0.7512 & 0.2475 \\
   0.8822 & 0.2475 & -2.3290 \\
  \end{array}\right]$.
The behaviors of the conjugate parameters $\beta_t^{R-CDY}$, $\beta_t^{R-CD}$ and $\beta_t^{R-DY}$
throughout the optimization are depicted in Fig. \ref{examplebeta}.
\begin{figure}[!htbp]
\centering
 \includegraphics[width=7cm,height=4cm]{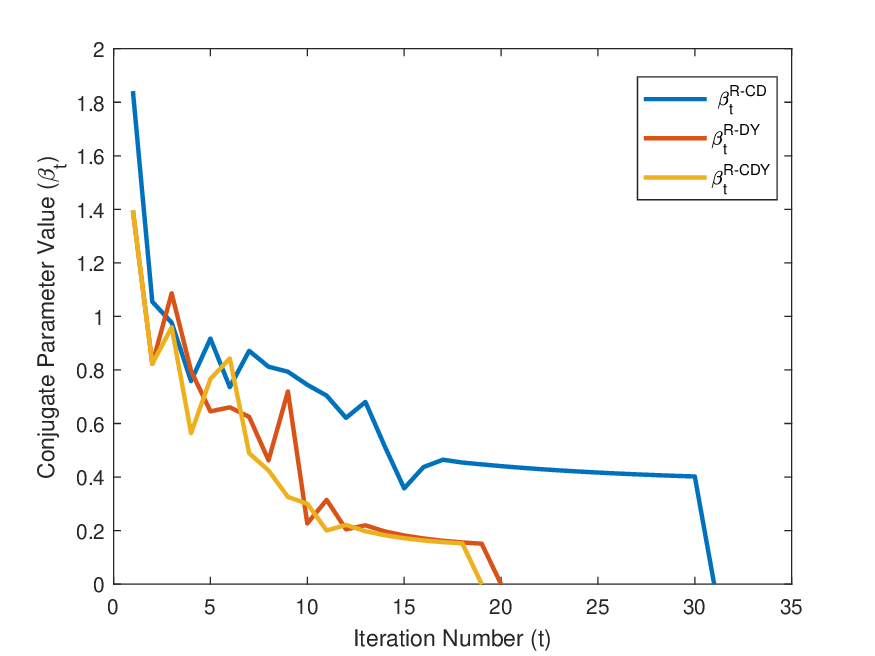}
\centering
\caption{Conjugate parameters evolution during iterations for Example \ref{exambeta}. }
\label{examplebeta}
\end{figure}
From Fig. \ref{examplebeta}, it follows that
the conjugate parameter $\beta_t^{R-CDY}$
is different from the parameters $\beta_t^{R-CD}$ and $\beta_t^{R-DY}$. Moreover,
  $\beta_t^{R-CDY}$ equals the smaller of parameters $\beta_t^{R-CD}$ and $\beta_t^{R-DY}$.
\end{example}

Now we give some characterizations of the conjugate parameters $\beta_t^{R-CD}$, $\beta_t^{R-DY}$ and $\beta_t^{R-CDY}$.

\bl\label{zlm}
Let the sequence $\{\omega^t\}$ be generated by Algorithm \ref{alg1}. If $\omega^t$ is not  a Pareto critical point, then the following statements hold:
\begin{enumerate}
  \item[{\rm (i)}]
 $\beta_t=\beta_t^{R-CD}$ satisfies \eqref{bxj}, and $d^t$  satisfies the sufficient descent property with $c=1-\xi$ and $\xi=\sigma$ when $\beta_t=\beta_t^{R-CD}$;

\item[{\rm (ii)}]
    $\beta_t=\beta_t^{R-DY}$ satisfies \eqref{bxj}, and  $d^t$ satisfies the sufficient descent property with $c=\frac{1}{1+\sigma}$ and $\xi=\frac{\sigma}{\sigma+1}$
    when $\beta_t=\beta_t^{R-DY}$;

    \item[{\rm (iii)}]
   $\beta_t=\beta_t^{R-CDY}$ satisfies \eqref{bxj},  and  $d^t$ satisfies  the sufficient descent property with $c=\frac{1}{1+\sigma}$ and $\xi=\frac{\sigma}{\sigma+1}$ when
$\beta_t=\beta_t^{R-CDY}$.
\end{enumerate}
\el

\proof
We prove the result by induction for three conjugate parameters $\beta_t=\beta_t^{R-CD}, \beta_t^{R-DY}, \beta_t^{R-CDY}$.
Since $d^0=s(\omega^0)$, it follows from
Lemma~\ref{bj} that $d^0$ is a descent direction
whenever Algorithm \ref{alg1} does not terminate at $t=0$.
So, \eqref{sd} holds at $t=0$ for any $c\in(0,1]$.
For $t\geq1$, suppose that $d^{t-1}$ is a descent direction for
$G$ at $\omega^{t-1}$. Then $g(\omega^{t-1},d^{t-1})<0 $
and $g(\omega^t,s(\omega^t))<0$.
By \eqref{nwol2}, we have
\begin{align}
	\left|
	g\left(\omega^t,
	\mathcal T_{\alpha_{t-1}d^{t-1}}(d^{t-1})
	\right)
	\right|
	\leq
	-\sigma g(\omega^{t-1},d^{t-1}).
	\label{cdy-wolfe-bound}
\end{align}
It implies that
\begin{align*}
	g\left(\omega^t,
	\mathcal T_{\alpha_{t-1}d^{t-1}}(d^{t-1})
	\right)
	-g(\omega^{t-1},d^{t-1})
	\geq
	-(1-\sigma)g(\omega^{t-1},d^{t-1})
	>0.
\end{align*}
Consequently, the three conjugate parameters $\beta_t^{R-CD}, \beta_t^{R-DY}$ and  $\beta_t^{R-CDY}$ are well
defined and nonnegative.

We now only need to prove that the three conjugate parameters $\beta_t^{R-CD}, \beta_t^{R-DY}$ and  $\beta_t^{R-CDY}$ satisfy \eqref{bxj}
when $g\left(\omega^t, \mathcal T_{\alpha_{t-1}d^{t-1}}(d^{t-1})\right)>0$, because it is trivial that the three conjugate parameters satisfy \eqref{bxj} when
 $g\left(\omega^t,\mathcal T_{\alpha_{t-1}d^{t-1}}(d^{t-1})\right)\leq0$.

{\rm (i)} By the definition of $\beta_t^{R-CD}$
and \eqref{cdy-wolfe-bound}, we obtain
\begin{align*}
	\beta_t^{R-CD}
	g\left(\omega^t,
	\mathcal T_{\alpha_{t-1}d^{t-1}}(d^{t-1})
	\right)
	&=
	\frac{
		g(\omega^t,s(\omega^t))
		g\left(\omega^t,
		\mathcal T_{\alpha_{t-1}d^{t-1}}(d^{t-1})
		\right)
	}{
		g(\omega^{t-1},d^{t-1})
	}
	\\
	&\leq
	-\sigma g(\omega^t,s(\omega^t)).
\end{align*}
Hence, $\beta_t^{R-CD}$ satisfies \eqref{bxj}
with $\xi=\sigma$.

{\rm (ii)} Again from \eqref{cdy-wolfe-bound}, we conclude that
\begin{align*}
	(1+\sigma)
	g\left(\omega^t,
	\mathcal T_{\alpha_{t-1}d^{t-1}}(d^{t-1})
	\right)
	\leq
	\sigma\left[
	g\left(\omega^t,
	\mathcal T_{\alpha_{t-1}d^{t-1}}(d^{t-1})
	\right)
	-g(\omega^{t-1},d^{t-1})
	\right],
\end{align*}
which implies that
\begin{align*}
	&\frac{
		g\left(\omega^t,
		\mathcal T_{\alpha_{t-1}d^{t-1}}(d^{t-1})
		\right)
	}{
		g\left(\omega^t,
		\mathcal T_{\alpha_{t-1}d^{t-1}}(d^{t-1})
		\right)
		-g(\omega^{t-1},d^{t-1})
	}
	\leq\frac{\sigma}{1+\sigma}.
\end{align*}
It follows from the definition of $\beta_t^{R-DY}$
that
\begin{align*}
	\beta_t^{R-DY}
	g\left(\omega^t,
	\mathcal T_{\alpha_{t-1}d^{t-1}}(d^{t-1})
	\right)
\leq
	-\frac{\sigma}{1+\sigma}
	g(\omega^t,s(\omega^t)).
\end{align*}
Therefore, $\beta_t^{R-DY}$ satisfies \eqref{bxj} with $\xi=\sigma/(1+\sigma)$.

{\rm (iii)} Since
   $g\left(\omega^t,\mathcal T_{\alpha_{t-1}d^{t-1}}(d^{t-1}) \right)>0$, then
  \begin{align*}
 \beta_t^{R-CDY}
 &=\frac{-g(\omega^t,s(\omega^t))}{\max\{g(\omega^t,\mathcal{T}_{\alpha_{t-1}d^{t-1}}(d^{t-1}))-g(\omega^{t-1},d^{t-1}),-g(\omega^{t-1},d^{t-1})\}}\\
 &= \frac{-g(\omega^t,s(\omega^t))}{g(\omega^t,\mathcal{T}_{\alpha_{t-1}d^{t-1}}(d^{t-1}))-g(\omega^{t-1},d^{t-1})}\\
 &= \beta_t^{R-DY}.
\end{align*}
This together with (ii) yields that
$\beta_t^{R-CDY}$ satisfies \eqref{bxj} with $\xi=\sigma/(1+\sigma)$.

Altogether, the three conjugate parameters $\beta_t^{R-CD}, \beta_t^{R-DY}$ and  $\beta_t^{R-CDY}$ satisfy \eqref{bxj}. It therefore follows from Lemma \ref{bate}  that $d^t$ is a descent direction and satisfies sufficient descent condition with $c=1-\xi$.
By induction, the desired results hold for all non-Pareto critical iterations.
The proof is completed.
\qed

Now, we give the nonnegativity and upper bound estimation of the conjugate parameter $\beta_t^{R-CDY}$, and the relation between the conjugate parameters
 $\beta_t^{R-CD}$ and $\beta_t^{R-CDY}$.

\bl\label{zcdy}\label{lem:5.1}
Let the sequence $\{\omega^t\}$ be generated by Algorithm \ref{alg1} and $d^t$
be a descent direction for $G$ at the non-Pareto critical point $\omega^t$. Then
 \begin{align*}
      0\leq \beta_t^{R-CDY} \leq \min\left\{ \frac{g(\omega^t,d^t)}{g(\omega^{t-1},d^{t-1})} ,\,  \beta_t^{R-CD} \right\},\,\,\forall \,  t\geq 1.
  \end{align*}
\el

\proof
If $\omega^t$ is a Pareto critical point and $\omega^{t-1}$ is not Pareto critical point of \eqref{mop2}, then $g(\omega^t,s(\omega^t))=0$ and $g(\omega^{t-1},d^{t-1})<0$ by Lemma \ref{gg}.
Then
$\beta_t^{R-CDY}= \beta_t^{R-CD} =0$.
If $\omega^t$ is not a Pareto critical point of problem \eqref{mop2}, then
\eqref{neg:1} and Lemma \ref{gg} show that  $g(\omega^t,s(\omega^t))<0$ and $g(\omega^{t-1},d^{t-1})<0$.
 Note that
\begin{align*}
\max\{g(\omega^t,\mathcal{T}_{\alpha_{t-1}d^{t-1}}(d^{t-1}))-g(\omega^{t-1},d^{t-1}),-g(\omega^{t-1},d^{t-1})\} \geq -g(\omega^{t-1},d^{t-1})>0.
\end{align*}
So, $0<\beta_t^{R-CDY} \leq \beta_t^{R-CD}$.
 Altogether, one has
     $0\leq\beta_t^{R-CDY} \leq \beta_t^{R-CD}$.

Note that
\begin{equation*}
\begin{split}
&g(\omega^t,d^t)\\
&\leq g(\omega^t,s(\omega^t))+\beta_t^{R-CDY}g(\omega^t,\mathcal{T}_{\alpha_{t-1}d^{t-1}}(d^{t-1}))\\
&= \frac{\max \left\{g(\omega^t,\mathcal{T}_{\alpha_{t-1}d^{t-1}}(d^{t-1}))-g(\omega^{t-1},d^{t-1}),\, -g(\omega^{t-1},d^{t-1})\right\}-g(\omega^t,\mathcal{T}_{\alpha_{t-1}d^{t-1}}(d^{t-1}))}{\max
\left\{g(\omega^t,\mathcal{T}_{\alpha_{t-1}d^{t-1}}(d^{t-1}))-g(\omega^{t-1},d^{t-1}),\, -g(\omega^{t-1},d^{t-1})\right\}}g(\omega^t,s(\omega^t))\\
&= \frac{\max \left\{ -g(\omega^{t-1},d^{t-1}),\, -g(\omega^{t-1},d^{t-1})-g(\omega^t,\mathcal{T}_{\alpha_{t-1}d^{t-1}}(d^{t-1}))\right\}}{\max
\left\{g(\omega^t,\mathcal{T}_{\alpha_{t-1}d^{t-1}}(d^{t-1}))-g(\omega^{t-1},d^{t-1}),\, -g(\omega^{t-1},d^{t-1})\right\}}g(\omega^t,s(\omega^t)) .
\end{split}
\end{equation*}
Taking into account that  $-g(\omega^{t-1},d^{t-1})>0$,  we have
\begin{equation*}
-g(\omega^t,s(\omega^t))
\leq \frac{\max\left\{g(\omega^t,\mathcal{T}_{\alpha_{t-1}d^{t-1}}(d^{t-1}))-g(\omega^{t-1},d^{t-1}),\, -g(\omega^{t-1},d^{t-1})\right\}}{\max
\left\{-g(\omega^{t-1},d^{t-1}), \, -g(\omega^{t-1},d^{t-1})-g(\omega^t,\mathcal{T}_{\alpha_{t-1}d^{t-1}}(d^{t-1}))\right\}}\left(-g(\omega^t,d^t) \right).
\end{equation*}
Consequently,  one has
\begin{equation*}
\begin{split}
\beta_t^{R-CDY}
\leq& \frac{-g(\omega^t,d^t)}{\max
\left\{-g(\omega^{t-1},d^{t-1}), \, -g(\omega^{t-1},d^{t-1})-g(\omega^t,\mathcal{T}_{\alpha_{t-1}d^{t-1}}(d^{t-1}))\right\}
}\\
=&\frac{-g(\omega^t,d^t)}{\max\left\{-g(\omega^t,\mathcal{T}_{\alpha_{t-1}d^{t-1}}(d^{t-1})), 0 \right\}
-g(\omega^{t-1},d^{t-1})}\\
\leq&\frac{g(\omega^t,d^t)}{g(\omega^{t-1},d^{t-1})}.
\end{split}
\end{equation*}
Therefore the desired result holds. The proof is completed.
\qed

The convergence of the Algorithm \ref{alg1}  with conjugate parameters $\beta_t^{R-CD}, \beta_t^{R-DY}$ and $ \beta_t^{R-CDY}$ follows directly  from  Theorem \ref{th0}.

\bt\label{thdy}
Assume that the conditions of Theorem \ref{th0} hold and $\beta_t=\beta_t^{R-CD}, \beta_t^{R-DY}, \beta_t^{R-CDY}$. Then
\begin{align*}
 \lim_{t\to\infty}
 \|s(\omega^t)\|_{\omega^t}=0.
 \end{align*}
\et

\proof
If $\beta_t=\beta_t^{R-CD}, \beta_t^{R-DY}, \beta_t^{R-CDY}$, it follows from  Lemma \ref{zlm} that $d^t$ satisfies sufficient descent condition. The rest proof is the same as that of Theorem \ref{th0}.
The proof is completed.\qed

\bt\label{thdy2}
Assume that the conditions of Theorem \ref{th00} hold and $\beta_t=\beta_t^{R-CD}, \beta_t^{R-DY}, \beta_t^{R-CDY}$. Then
$$\liminf_{t\rightarrow\infty} \|s(\omega^t) \|_{\omega^t}=0.$$
\et

\proof
If $\beta_t=\beta_t^{R-CD}, \beta_t^{R-DY}, \beta_t^{R-CDY}$, it follows from Lemma \ref{zlm} that $d^t$ satisfies sufficient descent condition. The rest of the proof is the same as that of Theorem \ref{th00}.
The proof is completed.\qed

\bt\label{thdy3}
Let
$\bar{\omega}$ be an accumulation point of the sequence $\{\omega^t\}$ generated by Algorithm~\ref{alg1}
with the average-type nonmonotone Wolfe line search
conditions \eqref{nwol1}--\eqref{ave}.
Assume that $\beta_t=\beta_t^{R-CD}, \beta_t^{R-DY}, \beta_t^{R-CDY}$,
and that Assumptions
\hyperref[A1]{$(A1)$}--\hyperref[A4]{$(A4)$} hold.
Then $\bar{\omega}$ is a Pareto critical point of problem \eqref{mop2} and there exists $\lambda\in(0,1)$ such that
$C^{t+2}-G(\bar\omega) \preceq \lambda\bigl[C^t-G(\bar\omega)\bigr]$,
\begin{equation*}
	G(\omega^t)-G(\bar\omega)
	\preceq
	\lambda^{\lfloor t/2\rfloor}
	\bigl[G(\omega^0)-G(\bar\omega)\bigr],\,\,t\geq0,
\end{equation*}
and
\begin{equation*}
 \|G(\omega^t)-G(\bar{\omega})\|  \leq \chi\lambda^{\lfloor(t-1)/2\rfloor} \|G(\omega^0)-G(\bar{\omega})\|,
\end{equation*}
 where $\chi:=\max\{1,\eta/(1-\eta)\}$ and $\lfloor t/2\rfloor$ denotes the largest integer
not exceeding $t/2$.
\et

\proof
If $\beta_t=\beta_t^{R-CD}, \beta_t^{R-DY}, \beta_t^{R-CDY}$, then
it follows from Lemma \ref{zlm} that $d^t$ satisfies sufficient descent condition. By Theorem \ref{thdy}, for $\beta_t=\beta_t^{R-CD}, \beta_t^{R-DY}, \beta_t^{R-CDY}$, we have
$\lim_{t\to\infty}\|s(\omega^t)\|_{\omega^t}=0$.
The rest proof is the same as that of Theorem \ref{rateth}.
The proof is completed.
\qed

We next present a tri-objective optimization problem on the unit sphere which involves genuinely conflicting objectives and validates the reasonableness of
Assumption~\hyperref[A3]{$(A3)$}.

\begin{example}\label{direction-example:3}
	Let us consider problem \eqref{mop2} on the unit sphere $\mathbb{S}^2:=\{\omega\in\mathbb{R}^3:\omega^{\top}\omega=1\}$,
	with the objective functions
$G_j(\omega):=\frac12\|\omega-a_j\|^2,\,j=1,2,3$, where
 $a_1:=(\sqrt{3}/2,0,1/2)^{\top}$,\,
$a_2:=(\sqrt{3}/2,0,-1/2)^{\top},\,
a_3:=(0,1,0)^{\top}\in \mathbb{R}^3$. Clearly, $a_1,a_2,a_3$ are weakly Pareto optimal solutions of problem \eqref{mop2} and $\|a_j\|=1$ for all $j=1,2,3$. $\mathbb{S}^2$ is equipped with the Riemannian metric induced by the Euclidean inner product. For any $\omega\in \mathbb{S}^2$,
  $T_\omega \mathbb{S}^2=\{v\in \mathbb{R}^3\,:\,\omega^{\top}v=0\}$.
Let $P_\omega :=\mathbb{I}-\omega\omega^{\top}$ denote the projection matrix onto $T_\omega \mathbb{S}^2$, where $\mathbb{I}$ is an identity matrix.  For $j=1,2,3$,
 $\operatorname{grad}G_j(\omega)=P_\omega(\omega-a_j)=(\mathbb{I}-\omega\omega^{\top})(\omega-a_j)
    =-a_j+\omega \omega^{\top}a_j
   = -P_\omega a_j$,
and
\begin{align}\label{Rgradient:3:1}
   \omega^{\top} \operatorname{grad}G_j(\omega)=-  \omega^{\top}P_\omega a_j=0.
\end{align}

We employ the following retraction and its associated differentiated retraction:
\[
R_\omega(\xi)=\frac{\omega+\xi}{\|\omega+\xi\|},\,\,\,
\mathcal T_\xi(\zeta)=
\frac{[\mathbb{I}-R_\omega(\xi)R_\omega(\xi)^{\top}]\zeta}
{\|\omega+\xi\|},
\]
where $\xi,\zeta\in T_\omega \mathbb{S}^2$.
Let $e_1:=(1,0,0)^{\top}, e_2:=(0,1,0)^{\top}$ and $e_3:=(0,0,1)^{\top}$
 be the standard basis of $\mathbb{R}^3$ and $V:=\operatorname{span}\{e_1,e_2\}$.
We choose the initial point
$\omega^0:=(\sqrt{3}/2,-1/2,0)^{\top}\in V\cap \mathbb{S}^2$.

Let us show that Assumption
 \hyperref[A3]{$(A3)$}
  holds for all initial points in $V\cap \mathbb{S}^2$ and for the R-CD, R-DY, and R-CDY conjugate parameters. In particular, we prove that at every nonterminal iteration $\omega^t$,
        $\|d^t\|_{\omega^t}\leq \frac{1}{1-\sigma}\|s(\omega^t)\|_{\omega^t}$.
Let $K_\omega:=\operatorname{conv}\{\operatorname{grad}G_j(\omega)\,:\, j=1,2,3\}$ denote the convex hull of  $\{\operatorname{grad}G_j(\omega)\,:\, j=1,2,3\}$ and let $p_\omega$ be the unique minimum-norm element of $K_\omega$, i.e., $p_\omega:= \arg\min_{z\in K_\omega} \| z\|^{2}_{\omega}$. Then
 $\langle z-p_\omega,p_\omega\rangle_\omega\geq0$ for all $z\in K_\omega$, and so,
  $g(\omega,-p_\omega)=-\|p_\omega\|_\omega^2$. Combined with \eqref{Rgradient:3:1}, we obtain that $p_\omega\in K_\omega\subset T_\omega \mathbb{S}^2$.
  Moreover, one has $-p_\omega\in T_\omega \mathbb{S}^2$ and
\[
\begin{aligned}
g(\omega,v)+\tfrac12\|v\|_\omega^2
\geq\langle p_\omega,v\rangle_\omega+\tfrac12\|v\|_\omega^2
=\tfrac12\|v+p_\omega\|_\omega^2-\tfrac12\|p_\omega\|_\omega^2\geq -\tfrac12\|p_\omega\|_\omega^2,\,\forall\, v\in T_\omega \mathbb{S}^2.
\end{aligned}
\]
This implies that the steepest descent direction $s(\omega)=-p_\omega$ and
\begin{equation}\label{eq:steepest}
 \langle\operatorname{grad}G_j(\omega),s(\omega)\rangle_\omega
\leq  g(\omega,s(\omega))=-\|s(\omega)\|_\omega^2,\,\,j=1,2,3.
\end{equation}

Define the diagonal matrix
    $Q:=\operatorname{diag}(1,1,-1)$. Then $Q a_1=a_2$, $Q a_2=a_1$, $Qa_3=a_3$,
    $Q\omega=\omega$ and $QP_\omega=P_\omega Q$ for all $\omega\in V\cap \mathbb{S}^2$.
    It follows that
\[
\begin{aligned}
Q\operatorname{grad}G_1(\omega)=\operatorname{grad}G_2(\omega),\,\,
Q\operatorname{grad}G_2(\omega)=\operatorname{grad}G_1(\omega),\,\,
Q\operatorname{grad}G_3(\omega)=\operatorname{grad}G_3(\omega).
\end{aligned}
\]
Since $Q$ is orthogonal and maps $T_\omega \mathbb{S}^2$ onto itself, we have
\[
g(\omega,Qv)=g(\omega,v),\,\, \|Qv\|_\omega=\|v\|_\omega,
\,\, v\in T_\omega \mathbb{S}^2.
\]
The objective in \eqref{s} is strongly convex and so has a unique solution $s(\omega)$. Its invariance under the matrix $Q$ implies that $Qs(\omega)=s(\omega)$, and so
\begin{equation}\label{eq:invariant-s}
s(\omega)\in V\cap T_\omega \mathbb{S}^2,\,\, \omega\in V\cap \mathbb{S}^2.
\end{equation}

Since $\omega^0\in V\cap \mathbb{S}^2$ and $d^0=s(\omega^0)$,  we have $d^0\in V\cap T_{\omega^0}\mathbb{S}^2$.
Assume that $\omega^t\in V\cap \mathbb{S}^2$ and $d^t\in V\cap T_{\omega^t}\mathbb{S}^2$. The retraction yields that
  $\omega^{t+1}=\frac{\omega^t+\alpha_t d^t}{\|\omega^t+\alpha_t d^t\|} \in V\cap \mathbb{S}^2$.
Then
\[
\mathcal T_{\alpha_t d^t}(d^t)=
\frac{d^t-\langle\omega^{t+1},d^t\rangle\omega^{t+1}}
{\|\omega^t+\alpha_t d^t\|}
\in V\cap T_{\omega^{t+1}} \mathbb{S}^2,
\]
where the inner product in the numerator is the ambient Euclidean inner product. According to \eqref{eq:invariant-s} and
     $d^{t+1}=s(\omega^{t+1})+\beta_{t+1}\mathcal T_{\alpha_t d^t}(d^t)$,
we obtain $d^{t+1}\in V\cap T_{\omega^{t+1}}\mathbb{S}^2$ whenever the algorithm continues. Therefore, by induction, all generated iterates  $\omega^{t}\in V\cap \mathbb{S}^2$ and all search directions $d^t\in V\cap T_{\omega^t}\mathbb{S}^2$.

At every nonterminal iteration $\omega^t$, $s(\omega^t)\ne0$. Since the dimension $\dim(V\cap T_{\omega^t}\mathbb{S}^2)=1$, there exists $k_t\in\mathbb R$ such that
\begin{equation}\label{eq:collinear}
d^t=k_t s(\omega^t).
\end{equation}
Clearly, $k_0=1$.
Assume inductively that $k_t>0$. Set
   $B_t :=-g(\omega^t,d_t)$, $h_t :=g(\omega^{t+1},\mathcal T_{\alpha_t d^t}(d^t))$.
It follows from the positive homogeneity of $g(\omega^t,\cdot)$ and \eqref{eq:steepest}
that $B_t=k_t\|s(\omega^t)\|_{\omega^t}^2>0$.
 Since $G(\omega)\succeq 0$ and the retraction is defined for all tangent vectors, the line search existence result in Lemma \ref{Positive:SS} applies to this descent direction. By the strong Wolfe condition \eqref{nwol2}, we have
   $|h_t|\leq\sigma B_t$ and $0<\delta<\sigma<1$.

If the algorithm terminates at $\omega^{t+1}$, no new search direction is needed.
Otherwise, since $s(\omega^{t+1}) \ne0$ and both $s(\omega^{t+1})$ and $\mathcal T_{\alpha_t d^t}(d^t)$ lie in the same one-dimensional subspace, there exists $\rho_t\in\mathbb R$ such that
  $\mathcal T_{\alpha_t d^t}(d^t)=\rho_t s(\omega^{t+1})$.
Substituting into the search direction update gives
\begin{equation}\label{eq:kupdate}
k_{t+1}=1+\beta_{t+1}\rho_t.
\end{equation}
If $\rho_t\geq0$, the positive homogeneity and \eqref{eq:steepest} imply that
      $h_t=-\rho_t\|s(\omega^{t+1})\|_{\omega^{t+1}}^2\leq 0$.
If $\rho_t<0$, multiplying \eqref{eq:steepest} by $\rho_t$ reverses the inequality, and thus
\[
\begin{aligned}
h_t =\max_{1\leq j\leq3}\left\{\rho_t
\langle\operatorname{grad}G_j(\omega^{t+1}),s(\omega^{t+1})\rangle_{\omega^{t+1}}\right\}
\geq-\rho_t\|s(\omega^{t+1})\|_{\omega^{t+1}}^2>0.
\end{aligned}
\]
Altogether, we have
\begin{equation}\label{eq:rho-bound}
|\rho_t|\|s(\omega^{t+1})\|_{\omega^{t+1}}^2\leq |h_t|\leq\sigma B_t.
\end{equation}

The R-CD, R-DY and R-CDY  parameters are given, respectively, by
\begin{align*}
 \beta_{t+1}^{\mathrm{R-CD}} =\frac{\|s(\omega^{t+1})\|_{\omega^{t+1}}^2}{B_t},\,\,
 \beta_{t+1}^{\mathrm{R-DY}} =\frac{\|s(\omega^{t+1})\|_{\omega^{t+1}}^2}{B_t+h_t},\,\,
 \beta_{t+1}^{\mathrm{R-CDY}} =\frac{\|s(\omega^{t+1})\|_{\omega^{t+1}}^2}{\max\{B_t+h_t,B_t\}}.
\end{align*}
All denominators are positive, since $B_t>0$ and $B_t+h_t\geq(1-\sigma)B_t>0$.

For the R-CD parameter,
using \eqref{eq:rho-bound} yields that
    $\left|\beta_{t+1}^{\mathrm{R-CD}}\rho_t\right| =\frac{|\rho_t|\|s(\omega^{t+1})\|_{\omega^{t+1}}^2}{B_t}\leq\sigma $.
It follows from \eqref{eq:kupdate} that
     $0<1-\sigma\leq k_{t+1}\leq1+\sigma$.

For the R-DY parameter,
if $\rho_t\geq0$, then $-\sigma B_t\leq h_t\leq0$ and
\[
0\leq\beta_{t+1}^{\mathrm{R-DY}}\rho_t
\leq\frac{\sigma B_t}{(1-\sigma)B_t}=\frac{\sigma}{1-\sigma}.
\]
Then $1\leq k_{t+1}\leq1/(1-\sigma)$.
If $\rho_t<0$, then $0<h_t\leq\sigma B_t$.  Combining this bound with  \eqref{eq:rho-bound}, we obtain
\[
\left|\beta_{t+1}^{\mathrm{R-DY}}\rho_t\right|
\leq\frac{h_t}{B_t+h_t}\leq\frac{\sigma}{1+\sigma},
\]
where the second inequality follows from monotonicity of $x/(B_t+x)$ for $x\geq0$. Due to $\beta_{t+1}^{\mathrm{R-DY}}\rho_t<0$, we have $1/(1+\sigma)\leq k_{t+1}<1$.
Combining the above two cases yields that
\[
0<\frac{1}{1+\sigma}\leq k_{t+1}\leq\frac{1}{1-\sigma}.
\]

For the R-CDY parameter, if $\rho_t\geq0$, then $h_t\leq0$ and
$\beta_{t+1}^{\mathrm{R-CDY}}=\beta_{t+1}^{\mathrm{R-CD}}$.
Since the product with $\rho_t$ is nonnegative, then $1\leq k_{t+1}\leq1+\sigma$.
If $\rho_t<0$, then $h_t>0$ and
$\beta_{t+1}^{\mathrm{R-CDY}}=\beta_{t+1}^{\mathrm{R-DY}}$.
Then $1/(1+\sigma)\leq k_{t+1}<1$.
Consequently, we get that
   $0<\frac{1}{1+\sigma}\leq k_{t+1}\leq1+\sigma$.

Since $k_0=1$, the preceding estimates establish positivity of $k_t$ by induction and provide a uniform upper bound at every nonterminal iteration. In view of $1+\sigma\leq1/(1-\sigma)$ and \eqref{eq:collinear}, we obtain
\[
\|d_t\|_{\omega^t}=k_t\|s(\omega^t)\|_{\omega^t}
\leq\frac{1}{1-\sigma}\|s(\omega^t)\|_{\omega^t}.
\]
Consequently, Assumption
 \hyperref[A3]{$(A3)$} holds for the R-CD, R-DY and R-CDY  conjugate parameters with the common constant $\bar c=1/(1-\sigma)$. Specifically, one may take $\bar c=1+\sigma$ for R-CD and R-CDY, and $\bar c=1/(1-\sigma)$ for R-DY. The argument can apply to both the average-type and max-type nonmonotone Wolfe line searches, since both impose the same strong Wolfe condition.
\end{example}

\section{Numerical experiments}\label{secex}
In this section, we give several numerical experiments for multiobjective optimization on the special Riemannian manifolds such as the
 unit sphere and Stiefel manifold. The experimental results illustrate the feasibility and competitiveness of Algorithm \ref{alg1}. All algorithms are implemented in MATLAB $2021a$ on an AMD Ryzen $5$ $4600$H desktop ($3.00$GHz). In our implementation, given $\delta:=10^{-4}$, $\sigma:=0.1$, $\epsilon:=5\sqrt{eps} ~({\rm where}~ eps:=2^{-52}\approx 2.22\times 10^{-16})$, we stop the methods when $\left|\nu(\omega)\right|\leq \epsilon$ or when the number of iterations reaches 5000. The initial trial step at $t=0$ is
 \[
 \alpha_{\mathrm{trial}}^0
 :=
 \min\left\{
 \max\left\{\frac{1}{\|s(\omega^0)\|_{\omega^0}},1\right\},
 10^{10}
 \right\}.
 \]
 For $t\geq1$, we use
 \[
 \alpha_{\mathrm{trial}}^t
 :=
 \min\left\{
 \max\left\{
 \alpha_{t-1}
 \frac{g(\omega^{t-1},d^{t-1})}
 {g(\omega^t,d^t)},
 0.02
 \right\},
 100
 \right\}.
 \]
 This selection is the same as the one in \cite{AVHZ}.
 For WLS, we set $C^t:=G(\omega^t)$. For ANWLS and MNWLS, we use
the average in \eqref{ave} and the maximum in
\eqref{maxc}, respectively.
Starting with $\alpha=\alpha_{\mathrm{trial}}^t$, at each trial, we compute
$x(\alpha)=R_{\omega^t}(\alpha d^t)$ and check that all objective values are
finite and satisfy
\[
G_j(x(\alpha))\leq C_j^t+\delta \alpha g(\omega^t,d^t),\,\, j=1,\ldots,m.
\]
Only if this test succeeds do we evaluate the Riemannian gradients
and compute the next condition,
\[
h_t(\alpha)=g\bigl(x(\alpha),\mathcal T_{\alpha d^t}(d^t)\bigr)
=\max_{1\leq j\leq m}
\left\langle \operatorname{grad}G_j(x(\alpha)),
DR_{\omega^t}(\alpha d^t)[d^t]\right\rangle_{x(\alpha)}.
\]
We accept $\alpha_t=\alpha$ if $h_t(\alpha)$ is finite and
$|h_t(\alpha)|\leq\sigma|g(\omega^t,d^t)|$. Thus the same step satisfies
\eqref{nwol1} and \eqref{nwol2}.

 To more clearly compare the performance of the tested methods, we utilize the performance profiles \cite{dm02}. For each algorithm $a$, performance profiles are described by plotting the (cumulative) distribution functions $b \mapsto \gamma_a$, as follows:
\begin{align*}
  \gamma_a(b):=\frac{1}{n_r} \left|\{r\in \Upsilon:p_{r,a}\leq b\} \right|,
\end{align*}
where $\Upsilon$ is the set of the test problem $r$, $n_r$ represents the total number of problems in $\Upsilon$, $\mathcal{A}$ is the set of the comparison algorithm $a$, $z_{r,a}$ is a performance metric, $p_{r,a}:=z_{r,a}/\min \{ z_{r,a}:a\in \mathcal{A}\}$ represents the performance ratio. We randomly selected $100$ starting points for each algorithm, ensuring that they follow a uniform random distribution within the respective boxes. In particular, test problems in this section are the corresponding unconstrained optimization problems without box constraints in Table \ref{tproblem}. The median number of iterations ($Iter$), the median number of function evaluations ($NF$),  the median number of gradient evaluations ($NG$), and CPU time ($Time$) are recorded.

We first consider a multiobjective
eigenvalue problem, which reduces to a
Rayleigh quotient problem when $m=1$.
The eigenvalue problem provides a powerful framework for analyzing and understanding complex systems. By decomposing the system into its basic components, we can deeply understand the stability, dynamics and behavior, otherwise it is difficult to distinguish. This makes them invaluable in various fields, from predicting material properties in physics to optimizing algorithms in computer science.

\be\label{ex1}
Let $C_j \in \mathbb{R}^{n\times n}$ be a symmetric matrix for $j \in \langle m\rangle$. The multiobjective eigenvalue problem is formulated as follows:
\begin{align*}
&\min G(\omega):=\left(\omega^{\top}C_1\omega,\omega^{\top}C_2\omega,\ldots,\omega^{\top}C_m\omega\right)^{\top},\\
&{\rm s.t.}\,\, \,\, \omega \in \mathcal{S}^{n-1}:=\{\omega\in \mathbb{R}^n\,:\,\omega^{\top}\omega=1\}.
\end{align*}
\ee

\begin{figure}[!htbp]
	\centering
	\includegraphics[width=12cm,height=6.8cm]{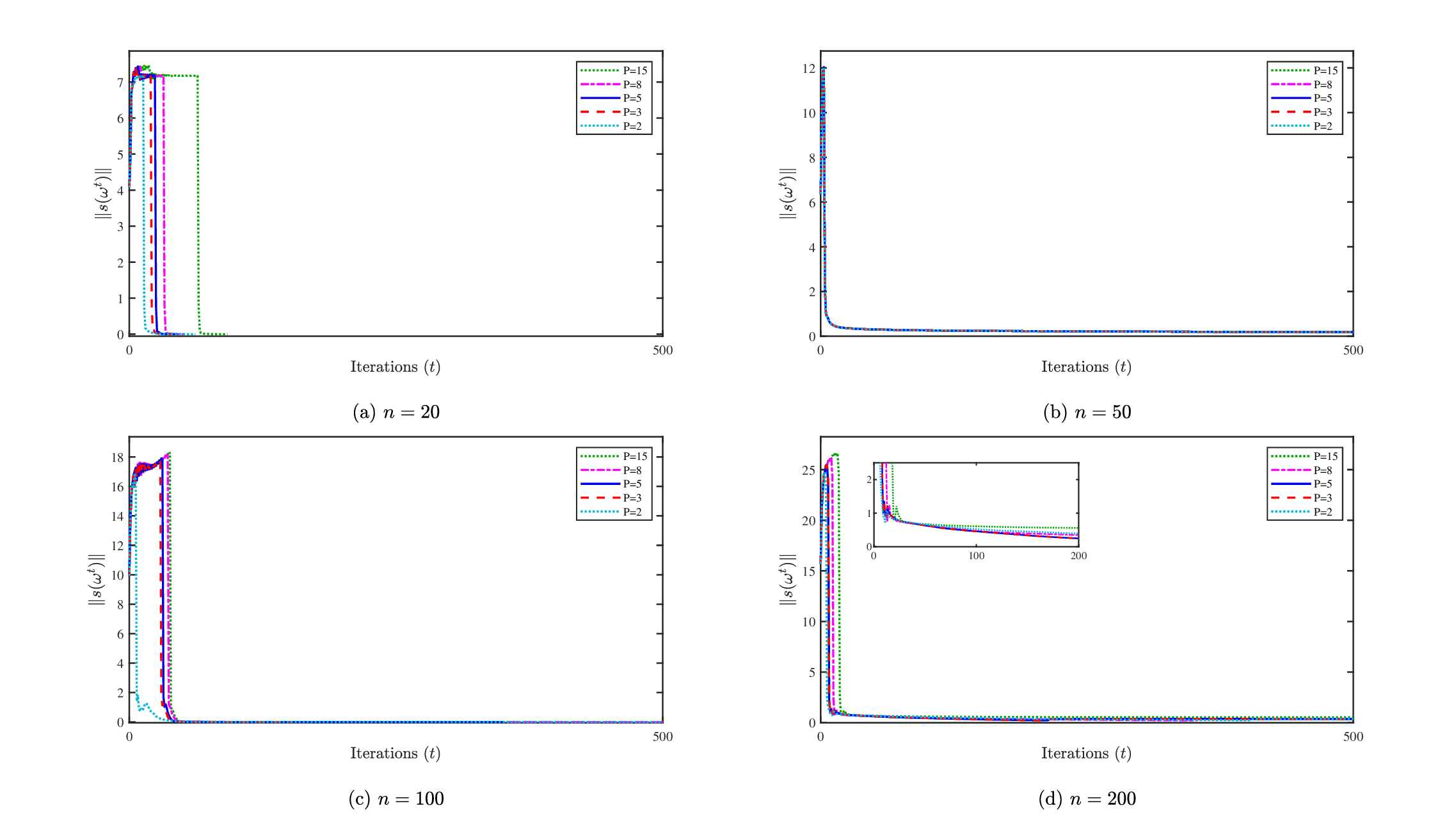}
\centering
\vspace{-0.3cm}
\caption{\normalsize Testing results of the parameter $P$ by CDY max-type nonmonotone conjugate gradient method for Example \ref{ex1}. }
\label{pxz}
\end{figure}

\begin{figure}[!htbp]
	\centering
	\includegraphics[width=12cm,height=6.8cm]{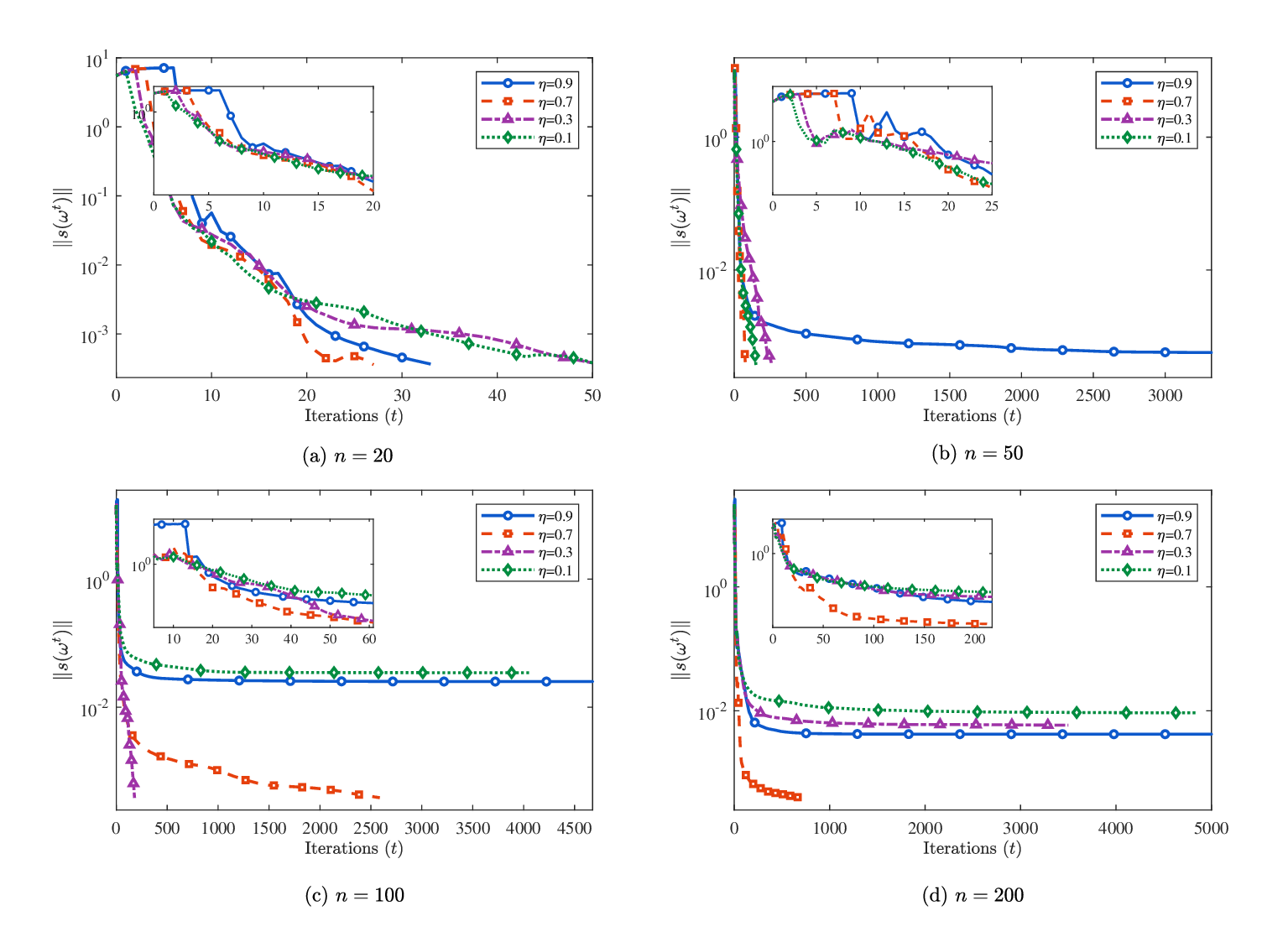}
	\centering
	\vspace{-0.3cm}
	\caption{\normalsize Testing results of the parameter $\eta$ by CDY average-type nonmonotone conjugate gradient method for Example \ref{ex1}. }
	\label{etaxz}
\end{figure}

Due to the influence of parameters $P$ and $\eta$ on the performance of the max-type and the average-type nonmonotone Wolfe line search in Algorithm \ref{alg1}, we have randomly generated matrices $C_j$ and selected $m=2$ in Example \ref{ex1} to identify the suitable parameters. Fig. \ref{pxz} and Fig. \ref{etaxz} show the results of the test. In four different dimensions, we report the evolutions of $\|s(\omega^t)\|$ with respect to iterations for the five variants of the CDY max-type nonmonotone method. In Fig. \ref{pxz}, the solver with $P=5$ has been shown to be the most effective. In fact, the variant with $P=2$ retains insufficient information on iterations, potentially compromising the performance of the algorithm. Conversely, if $P$ is set too big, the increased storage requirements could lead to significant computational costs. Consequently, we take $P=5$ in the max-type Wolfe line search for the remainder of this section.
Fig.~\ref{etaxz} illustrates the influence of $\eta$ on the average-type nonmonotone conjugate gradient method for different dimensions. The results indicate
that the performance depends on both $\eta$ and the problem dimension. Among the tested values, $\eta=0.7$ yields a faster reduction in the
stationarity measure for $n=20$, $50$, and $200$, whereas $\eta=0.3$ performs better for $n=100$.
Based on its favorable overall performance, we select $\eta=0.7$ for the subsequent experiments in this section.

\vspace{-0.2cm}

Tables~\ref{e1t1} and~\ref{e1t2} show the numerical results
for Example~\ref{ex1} with $m=2$ and $m=3$, respectively.
We compare the proposed CDY method with the CD~\cite{cf25}
and DY~\cite{n23} conjugate gradient methods under three
line search strategies, namely, the Wolfe line search (WLS),
the max-type nonmonotone Wolfe line search (MNWLS), and
the average-type nonmonotone Wolfe line search (ANWLS).
The nonmonotone quasi-Newton method (ANQNM)~\cite{ll23}
is also included for comparison.
For a fair comparison, ANQNM uses the same initial
points and stopping criterion as the conjugate
gradient methods described above.
For ANQNM, we maintain a symmetric positive
definite Hessian approximation $B_j^t$ for each objective
function $G_j$, $j=1,\ldots,m$.
The Hessian approximations are initialized as
$B_j^0 :=\mathbb{I}_n$, and the corresponding quadratic models
are restricted to the tangent space.
Let $U_t$ denote the vector transport \cite{Qi2010},
we form the transported model, displacement, and gradient difference
in the new tangent space:
\begin{align*}
\widehat B_j=U_t B_j^t U_t^\top,\,\,
p=\alpha_t U_t d^t,\,\,
z_j=\operatorname{grad}G_j(\omega^{t+1})-U_t\operatorname{grad}G_j(\omega^t).
\end{align*}
For each $j$, set $b_j :=\widehat B_j p$, $r_j :=p^\top b_j$ and
$c_j :=p^\top z_j$. Powell damping replaces $z_j$ by
\begin{align*}
\widetilde z_j=\theta_j z_j+(1-\theta_j)b_j,\,\,\,
\theta_j=\begin{cases}
	1,&c_j\ge0.2r_j,\\
	0.8r_j/(r_j-c_j),&c_j<0.2r_j.
\end{cases}
\end{align*}
For $r_j>0$, this ensures $p^\top\widetilde z_j\ge0.2r_j>0$.
We then apply the BFGS update to the Hessian approximation:
\begin{align*}
  B_j^{t+1}:=\widehat B_j-\frac{b_jb_j^\top}{r_j}+\frac{\widetilde z_j\widetilde z_j^\top}{p^\top\widetilde z_j}.
   \end{align*}
The proposed CDY parameter generally outperforms CD and DY
under the same line search strategy.
Among the three line search strategies, ANWLS yields the
best overall performance, whereas MNWLS requires additional
storage for previous function values and performs less
consistently.
Although ANQNM requires fewer iterations in some cases,
CDY-ANWLS consistently achieves the fewest gradient
evaluations and the shortest computational time.
Therefore, these results highlight the computational
advantages of CDY-ANWLS.

\begin{table}[!htbp]
	\centering
	\small
	\renewcommand{\arraystretch}{0.85}
	\setlength{\tabcolsep}{3pt}
	\caption{\normalsize Comparative results of
		several methods for Example~\ref{ex1}
		with $m=2$.}
	\label{e1t1}
	\resizebox{\textwidth}{!}{
		\begin{tabular}{cl|lll|lll|lll|l}
			\hline
			& & \multicolumn{3}{c|}{WLS}
			& \multicolumn{3}{c|}{MNWLS}
			& \multicolumn{3}{c|}{ANWLS}
			& \multirow{2}{*}{ANQNM}\\
			\cline{3-11}
			$n$ & Metric
			& CD & DY & CDY
			& CD & DY & CDY
			& CD & DY & CDY & \\
			\midrule
			\multirow{4}{*}{20}
			& $Iter$
			& 4200.5 & 2491 & 210
			& 4800.5 & 1438 & 183.5
			& 1800.5 & 2100.5 & 171.5 & 177\\
			& $NF$
			& 95000 & 97679 & 4771
			& 99000.5 & 52134 & 3997
			& 25000 & 32000.5 & 2900 & 4511\\
			& $NG$
			& 18000 & 14480 & 1263
			& 19500 & 10909 & 1429
			& 5000 & 6000 & 850 & 2791\\
			& Time
			& 8.5000 & 0.9118 & 0.0593
			& 9.2000 & 0.5336 & 0.0560
			& 0.5000 & 0.6500 & 0.0350 & 0.3101\\
			\midrule
			\multirow{4}{*}{100}
			& $Iter$
			& 4500 & 1901 & 850
			& 4950 & 3200.5 & 1475
			& 1100 & 1350 & 310 & 1082\\
			& $NF$
			& 98000 & 10633 & 15000
			& 99500 & 25000 & 39397
			& 12000 & 15000 & 5000 & 29001.5\\
			& $NG$
			& 19000 & 13011 & 3000
			& 19800 & 5000 & 10950
			& 2500 & 3100 & 1000 & 20115\\
			& Time
			& 8.9000 & 3.9000 & 1.2000
			& 9.5000 & 2.5000 & 1.0325
			& 0.4500 & 0.5500 & 0.1200 & 5.6100\\
			\midrule
			\multirow{4}{*}{200}
			& $Iter$
			& 4900 & 1793.5 & 1200
			& 4990 & 3500 & 1759
			& 1500 & 1800 & 420 & 366\\
			& $NF$
			& 99500 & 10578 & 22000
			& 99900 & 30000 & 53605
			& 18000 & 21000 & 7000 & 25121.5\\
			& $NG$
			& 19800 & 2859.5 & 4500
			& 19950 & 6000 & 13386
			& 3500 & 4200 & 1500 & 11140\\
			& Time
			& 9.8000 & 9.0000 & 2.5000
			& 9.9000 & 3.2000 & 3.0606
			& 0.7000 & 0.8500 & 0.2000 & 2.0321\\
			\bottomrule
	\end{tabular}}
\end{table}

\begin{table}[!htbp]
	\centering
	\small
	\renewcommand{\arraystretch}{0.85}
	\setlength{\tabcolsep}{3pt}
	\caption{\normalsize Comparative results of
		several methods for Example~\ref{ex1}
		with $m=3$.}
	\label{e1t2}
	\resizebox{\textwidth}{!}{
		\begin{tabular}{cl|lll|lll|lll|l}
			\hline
			& & \multicolumn{3}{c|}{WLS}
			& \multicolumn{3}{c|}{MNWLS}
			& \multicolumn{3}{c|}{ANWLS}
			& \multirow{2}{*}{ANQNM}\\
			\cline{3-11}
			$n$ & Metric
			& CD & DY & CDY
			& CD & DY & CDY
			& CD & DY & CDY & \\
			\midrule
			\multirow{4}{*}{20}
			& $Iter$
			& 867.5 & 526.5 & 132
			& 739.5 & 526.5 & 129
			& 250.5 & 220 & 85 & 50\\
			& $NF$
			& 47737.5 & 24516 & 4321.5
			& 36525.5 & 24909 & 4173
			& 6000 & 5200 & 2000 & 1911.5\\
			& $NG$
			& 7885.5 & 4656 & 1239
			& 8502 & 6079.5 & 1647
			& 1500 & 1300 & 500 & 898\\
			& Time
			& 0.4186 & 0.2414 & 0.0554
			& 0.3629 & 0.2729 & 0.0589
			& 0.0800 & 0.0700 & 0.0200 & 0.0441\\
			\midrule
			\multirow{4}{*}{100}
			& $Iter$
			& 4600 & 829.5 & 319.5
			& 4850 & 2800 & 252.5
			& 450 & 380 & 150 & 144.5\\
			& $NF$
			& 92000 & 33837 & 11635.5
			& 97000 & 22000 & 8847
			& 9500 & 8000 & 3500 & 9811\\
			& $NG$
			& 18400 & 7471.5 & 2907
			& 19400 & 4400 & 3015
			& 2400 & 2000 & 800 & 4012\\
			& Time
			& 9.2000 & 0.7344 & 0.6548
			& 9.7000 & 1.5000 & 0.5590
			& 0.1500 & 0.1200 & 0.0500 & 0.0910\\
			\midrule
			\multirow{4}{*}{200}
			& $Iter$
			& 4800 & 4465.5 & 1500
			& 4980 & 3100 & 3013
			& 600 & 520 & 200 & 313\\
			& $NF$
			& 96000 & 51672 & 25000
			& 99600 & 28000 & 28121
			& 12000 & 10000 & 4500 & 21140.5\\
			& $NG$
			& 19200 & 15087.5 & 5000
			& 19920 & 5600 & 5620
			& 3000 & 2500 & 1000 & 8126\\
			& Time
			& 9.6000 & 3.9000 & 2.8000
			& 9.9600 & 1.8000 & 1.9751
			& 0.2000 & 0.1800 & 0.0700 & 0.8155\\
			\bottomrule
	\end{tabular}}
\end{table}

Stiefel manifolds describe sets of matrices with specific orthogonality conditions and can provide a basis for understanding more complex manifolds and geometric structures, which has important applications in machine learning, data analysis, signal processing, and control theory. Next, we consider the following multiobjective matrix Procrustes problem on the Stiefel manifold:

\be\label{ex2}
Given $C_j \in \mathbb{R}^{n\times n}$ and $D_j \in \mathbb{R}^{p\times p}$ for $j \in \langle m\rangle$, then problem is formulated as:
\begin{align*}
&\min G(W):=\left(\|C_1W-WD_1\|_F,\|C_2W-WD_2\|_F,\ldots,\|C_mW-WD_m\|_F\right)^{\top},\\
&{\rm s.t.} \,\, W \in St(p,n):=\{W\in \mathbb{R}^{n\times p}\,:\, W^{\top}W=I\},
\end{align*}
where $\mathbb{I}\in \mathbb{R}^{p \times p}$ is the identity matrix,
$\|\cdot\|_F$ denotes the Frobenius norm,
the entries of $C_j$ and $D_j$ are independently
generated from the standard normal distribution,
and $St(p,n)$ is a Stiefel manifold.

\ee

In Tables \ref{e2t1} and \ref{e2t2}, the numerical results of Example \ref{ex2} once again verify the findings stated in Example \ref{ex1}.
Among the conjugate gradient methods, CDY-ANWLS
consistently achieves the best performance in terms of
all four metrics.
Although ANQNM requires slightly fewer iterations in
most cases, CDY-ANWLS requires fewer function and
gradient evaluations and less computational time.
These results further demonstrate the computational
efficiency of the proposed method.

\begin{table}[H]
	\centering
	\small
	\renewcommand{\arraystretch}{0.85}
	\setlength{\tabcolsep}{3pt}
	\caption{\normalsize Comparative results of
		several methods for Example~\ref{ex2}
		with $m=2$.}
	\label{e2t1}
	\resizebox{\textwidth}{!}{
		\begin{tabular}{cl|lll|lll|lll|l}
			\hline
			& & \multicolumn{3}{c|}{WLS}
			& \multicolumn{3}{c|}{MNWLS}
			& \multicolumn{3}{c|}{ANWLS}
			& \multirow{2}{*}{ANQNM}\\
			\cline{3-11}
			$(n,p)$ & Metric
			& CD & DY & CDY
			& CD & DY & CDY
			& CD & DY & CDY &\\
			\midrule
			\multirow{4}{*}{$(10,4)$}
			& $Iter$
			& 1650 & 1160 & 660
			& 1470 & 1150 & 640
			& 1180 & 1020 & 310 & 292\\
			& $NF$
			& 198470 & 77670 & 88920
			& 191440 & 73950 & 70970
			& 102380 & 67700 & 51460 & 64201\\
			& $NG$
			& 62790 & 59450 & 48700
			& 51982 & 57000 & 45470
			& 49730 & 47910 & 19520 & 19619\\
			& Time
			& 23.0320 & 22.2060 & 17.9920
			& 23.1182 & 21.3410 & 17.3330
			& 21.3290 & 14.8840 & 14.6580 & 14.7701\\
			\midrule
			\multirow{4}{*}{$(25,8)$}
			& $Iter$
			& 1930 & 3370 & 1830
			& 1610 & 2800 & 1410
			& 1300 & 2580 & 1260 & 1256.5\\
			& $NF$
			& 403810 & 112350 & 85540
			& 378471 & 96410 & 74300
			& 284250 & 90490 & 68960 & 70299\\
			& $NG$
			& 113600 & 69590 & 57910
			& 106430 & 62110 & 49400
			& 80930 & 49900 & 45950 & 47810\\
			& Time
			& 103.4700 & 106.2600 & 56.3310
			& 91.4360 & 66.1280 & 48.4630
			& 68.7880 & 61.6970 & 42.6390 & 48.0927\\
			\bottomrule
	\end{tabular}}
\end{table}

\begin{table}[H]
	\centering
	\small
	\renewcommand{\arraystretch}{0.85}
	\setlength{\tabcolsep}{3pt}
	\caption{\normalsize Comparative results of several methods
		for Example~\ref{ex2} with $m=3$.}
	\label{e2t2}
	\resizebox{\textwidth}{!}{
		\begin{tabular}{cl|lll|lll|lll|l}
			\hline
			& & \multicolumn{3}{c|}{WLS}
			& \multicolumn{3}{c|}{MNWLS}
			& \multicolumn{3}{c|}{ANWLS}
			& \multirow{2}{*}{ANQNM}\\
			\cline{3-11}
			$(n,p)$ & Metric
			& CD & DY & CDY
			& CD & DY & CDY
			& CD & DY & CDY & \\
			\midrule
			\multirow{4}{*}{$(10,4)$}
			& $Iter$
			& 1390 & 1250.5 & 1150
			& 1390 & 1160 & 1120
			& 1200 & 1121 & 790 & 771\\
			& $NF$
			& 89340 & 85940 & 74780
			& 82501 & 82400 & 69360
			& 70190 & 74530 & 64520 & 67403\\
			& $NG$
			& 71290 & 52190 & 48290
			& 64420 & 47590 & 46110
			& 45310 & 46090 & 44400 & 45011\\
			& Time
			& 28.8860 & 21.6070 & 19.4190
			& 26.0500 & 20.6060 & 18.0720
			& 19.0680 & 18.7210 & 17.8090 & 18.3300\\
			\midrule
			\multirow{4}{*}{$(25,8)$}
			& $Iter$
			& 2430 & 1330 & 1320
			& 2230 & 1250 & 1320
			& 1440 & 1240 & 990 & 992\\
			& $NF$
			& 69570 & 67320 & 66340
			& 84790 & 58910 & 61310
			& 76670 & 57350 & 56590 & 57019\\
			& $NG$
			& 66530 & 51150 & 52570
			& 63850 & 48580 & 46280
			& 50780 & 45580 & 40390 & 41952\\
			& Time
			& 83.1470 & 71.6100 & 71.4470
			& 65.6580 & 63.7161 & 71.1820
			& 74.4050 & 63.0510 & 57.6495 & 64.0121\\
			\bottomrule
	\end{tabular}}
\end{table}

Table \ref{tproblem} lists the test problems, including the problem name, the
corresponding reference, the numbers of variables, and the numbers of objectives for each test problem. In this paper, unlike the references in the table, all problems in Table \ref{tproblem} are defined on the manifold in Example \ref{ex1}. To clearly show the performance of the three line search methods, we fixed a conjugate parameter in case of $m=2$ and ran three different line search conjugate gradient methods. Figs. \ref{cdls}-\ref{hcyls} highlight the clear advantage of ANWLS in terms of  the number of function and gradient evaluations. Figs. \ref{wls}-\ref{anwls} demonstrate the performance test results for each line search with the three conjugate parameters when $m=3$. The CDY conjugate parameter appears to be more competitive in terms of CPU time. In Fig. \ref{zong}, we give experimental results of all comparison algorithms.
For multiobjective optimization problems with more than three objectives, we record the numerical results of the proposed conjugate gradient method with ANWLS in Table \ref{mobj}.

\begin{figure}[!htbp]
	\centering
	\subfigure[Iterations]{
		\includegraphics[width=5.5cm,height=4cm]{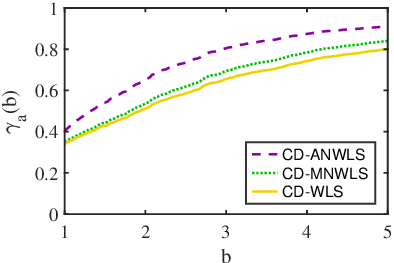}}
	\subfigure[The number of function evaluations]{
		\includegraphics[width=5.5cm,height=4cm]{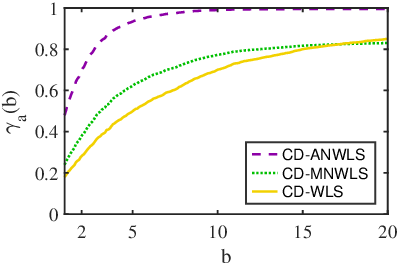}}
	
	\caption{Performance profiles of the CD conjugate
		gradient method under three line searches, using
		100 initial points per test problem with $m=2$.}
	\label{cdls}
\end{figure}

\begin{figure}[!htbp]
	\ContinuedFloat
	\centering
	\setcounter{subfigure}{2}
	\subfigure[The number of gradient evaluations]{%
		\includegraphics[width=0.32\textwidth]{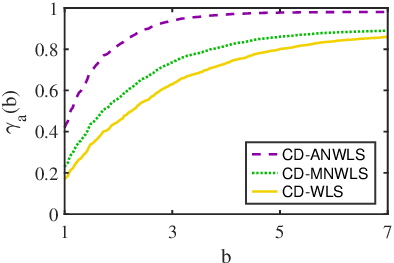}}
	\hfill
	\subfigure[The number of vector steepest descent evaluations]{%
		\includegraphics[width=0.32\textwidth]{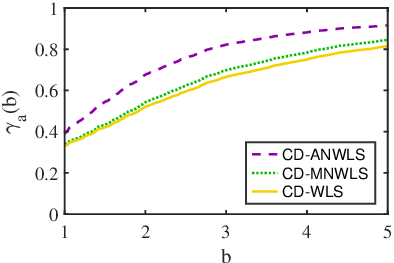}}
	\hfill
	\subfigure[CPU time]{%
		\includegraphics[width=0.32\textwidth]{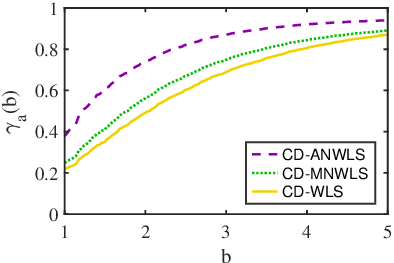}}
	
	\caption[]{Performance profiles of the CD conjugate
		gradient method (continued).}
\end{figure}

\vspace{0.3cm}
	\begingroup
	\small
	\renewcommand{\arraystretch}{0.85}
	\setlength{\tabcolsep}{8pt}
	\setlength{\aboverulesep}{1pt}
	\setlength{\belowrulesep}{1pt}
	\setlength{\LTpre}{4pt}
	\setlength{\LTpost}{4pt}
	\rowcolors{2}{gray!10}{gray!20}
\begin{longtable}{lcccccc}
\caption{List of test problems.}
\label{tproblem}\\
\toprule
\rowcolor{gray!40}
Problem &Source &$n$ &$m$ &$\omega_l$ &$\omega_u$ &Convex\\
\midrule
BK1&\cite{hh06}&2&2&-(5,5)&(10,10)&Y\\
DD1&\cite{dd98}&5&2&-(20,\ldots,20)&(20,\ldots,20)&N\\
FDS-1&\cite{f09}&200&3&-(2,\ldots,2)&(2,\ldots,2)&Y\\
FDS-2&\cite{f09}&500&3&-(2,\ldots,2)&(2,\ldots,2)&Y\\
IKK1&\cite{hh06}&2&2&-(50,50)&(50,50)&Y\\
JOS1-1&\cite{hh06}&10&2&-(2,\ldots,2)&(2,\ldots,2)&Y\\
JOS1-2&\cite{hh06}&100&2&-(2,\ldots,2)&(2,\ldots,2)&Y\\
JOS1-3&\cite{hh06}&1000&2&-(2,\ldots,2)&(2,\ldots,2)&Y\\
MMR1&\cite{mm08}&2&2&(0.1,0)&(1,1)&N\\
MMR5-1&\cite{mm08}&200&2&-(5,\ldots,5)&(5,\ldots,5)&N\\
MMR5-2&\cite{mm08}&500&2&-(5,\ldots,5)&(5,\ldots,5)&N\\
MOP1&\cite{hh06}&2&1&-$10^5$&$10^5$&N\\
MOP2&\cite{hh06}&2&2&-(1,1)&(1,1)&N\\
MOP5&\cite{hh06}&2&3&-(1,1)&(1,1)&N\\
MOP7&\cite{hh06}&2&3&-(400,400)&(400,400)&Y\\
PNR&\cite{hh06}&2&2&-(2,2)&(2,2)&Y\\
SK1&\cite{hh06}&1&2&-(100,100)&(100,100)&N\\
SLCDT2&\cite{sl08}&10&3&-(1,\ldots,1)&(1,\ldots,1)&Y\\
SSFYY2&\cite{hh06}&1&2&-(100,100)&(100,100)&Y\\
T2&\cite{te19}&2&2&-(2,2)&(2,2)&N\\
T4&\cite{te19}&2&10&-(10,\ldots,10)&(10,10)&Y\\
Toi4&\cite{t83}&4&2&-(2,2,2,2)&(5,5,5,5)&Y\\
Toi10&\cite{t83}&50&49&-(2,2,2,2)&(2,2,2,2)&N\\
Toi10-2&\cite{t83}&100&99&-(2,2,2,2)&(2,2,2,2)&N\\
VU1&\cite{hh06}&2&2&-(3,3)&(3,3)&N\\
\bottomrule
\end{longtable}
\endgroup
\newpage

\begin{figure}[!htbp]
	\centering
	\setcounter{subfigure}{0}
	\subfigure[Iterations]{
		\includegraphics[width=5.5cm,height=4cm]{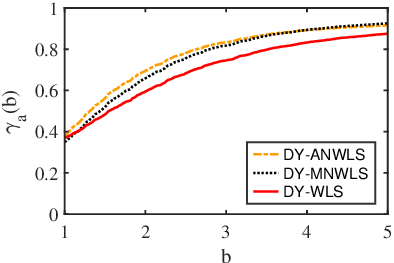}}
	\subfigure[The number of function evaluations]{
		\includegraphics[width=5.5cm,height=4cm]{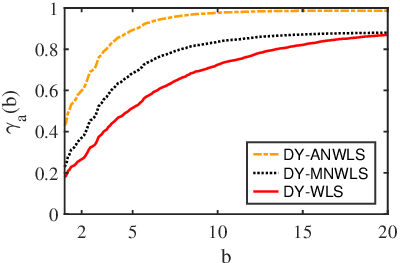}}
	
	\caption{Performance profiles of the DY conjugate gradient method under three line searches, using
		100 initial points per test problem with $m=2$.}
	\label{dyls}
\end{figure}

\begin{figure}[!htbp]
	\ContinuedFloat
	\centering
	\setcounter{subfigure}{2}
	\subfigure[The number of gradient evaluations]{%
		\includegraphics[width=0.32\textwidth]{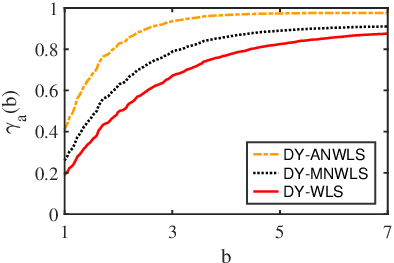}}
	\subfigure[The number of vector steepest descent evaluations]{%
		\includegraphics[width=0.32\textwidth]{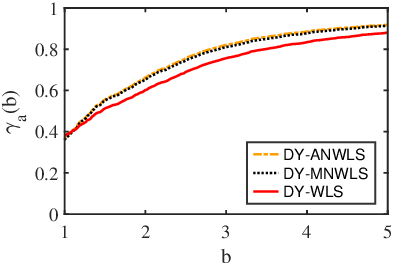}}
	\subfigure[CPU time]{%
		\includegraphics[width=0.32\textwidth]{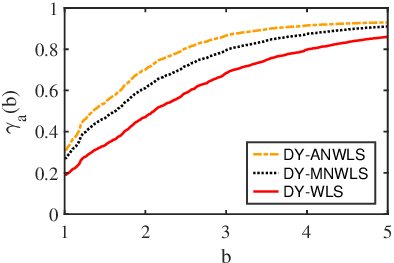}}
	
	\caption[]{Performance profiles of the DY conjugate
		gradient method (continued).}
\end{figure}

\begin{figure}[!htbp]
	\centering
	\setcounter{subfigure}{0}
	\subfigure[Iterations]{
		\includegraphics[width=5.5cm,height=4cm]{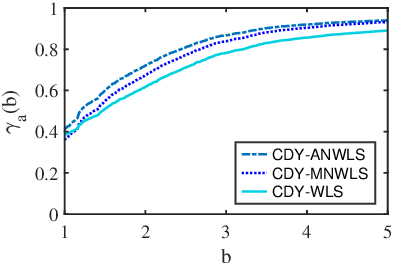}}
	\subfigure[The number of function evaluations]{
		\includegraphics[width=5.5cm,height=4cm]{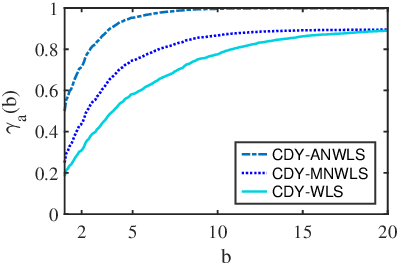}}
	
	\caption{Performance profiles of the CDY conjugate gradient method under three line searches, using
		100 initial points per test problem with $m=2$.}
	\label{hcyls}
\end{figure}

\begin{figure}[!htbp]
	\ContinuedFloat
	\centering
	\setcounter{subfigure}{2}
	\subfigure[The number of gradient evaluations]{%
		\includegraphics[width=0.31\textwidth]{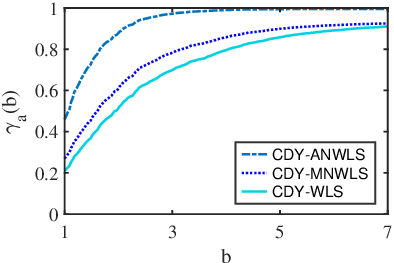}}
	\hfill
	\subfigure[The number of vector steepest descent evaluations]{%
		\includegraphics[width=0.31\textwidth]{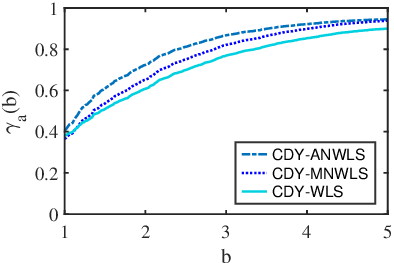}}
	\hfill
	\subfigure[CPU time]{%
		\includegraphics[width=0.31\textwidth]{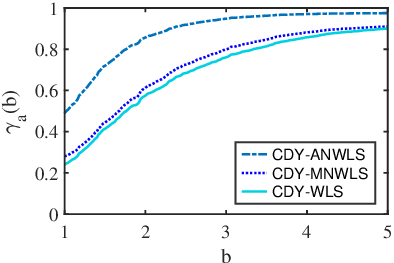}}
	
	\caption[]{Performance profiles of the CDY conjugate
		gradient method (continued).}
\end{figure}

\begin{figure}[!htbp]
	\centering
	\setcounter{subfigure}{0}
	\subfigure[Iterations]{
		\includegraphics[width=5.5cm,height=4cm]{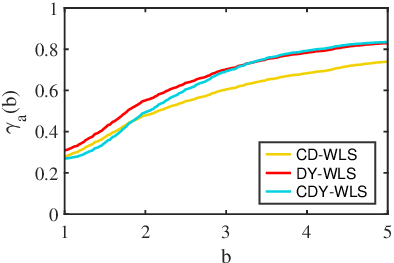}}
	\subfigure[The number of function evaluations]{
		\includegraphics[width=5.5cm,height=4cm]{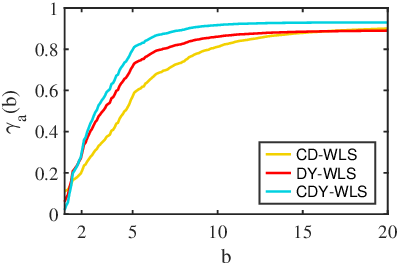}}
	
	\caption{Performance profiles of three monotone conjugate gradient methods, using
		100 initial points per test problem with $m=3$.}
	\label{wls}
\end{figure}

\begin{figure}[!htbp]
	\ContinuedFloat
	\centering
	\setcounter{subfigure}{2}
	\subfigure[The number of gradient evaluations]{%
		\includegraphics[width=0.31\textwidth]{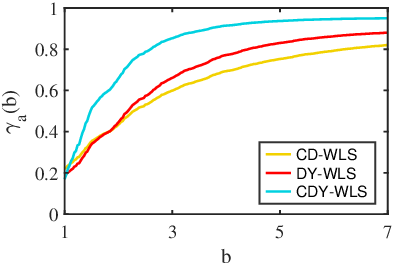}}
	\hfill
	\subfigure[The number of vector steepest descent evaluations]{%
		\includegraphics[width=0.31\textwidth]{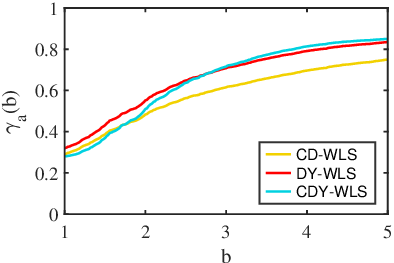}}
	\hfill
	\subfigure[CPU time]{%
		\includegraphics[width=0.31\textwidth]{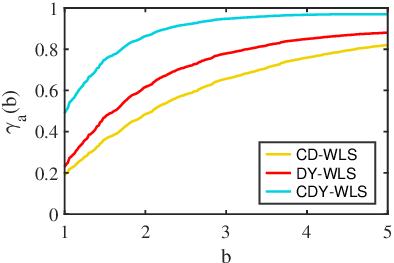}}
	
	\caption[]{Performance profiles of three monotone conjugate gradient methods (continued).}
\end{figure}

\begin{figure}[!htbp]
	\centering
	\setcounter{subfigure}{0}
	\subfigure[Iterations]{
		\includegraphics[width=5.5cm,height=4cm]{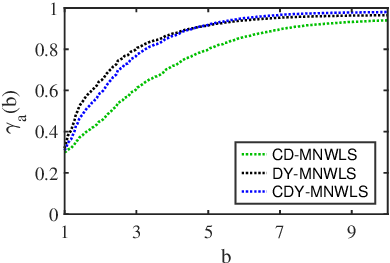}}
	\subfigure[The number of function evaluations]{
		\includegraphics[width=5.5cm,height=4cm]{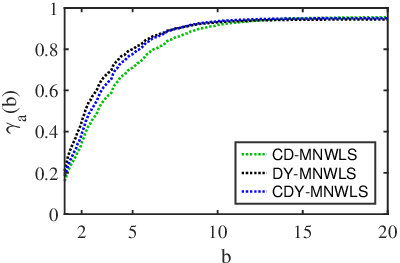}}
	
	\caption{Performance profiles of three max-type nonmonotone conjugate gradient methods, using
		100 initial points per test problem with $m=3$.}
	\label{mwls}
\end{figure}

\begin{figure}[!htbp]
	\ContinuedFloat
	\centering
	\setcounter{subfigure}{2}
	\subfigure[The number of gradient evaluations]{%
		\includegraphics[width=0.31\textwidth]{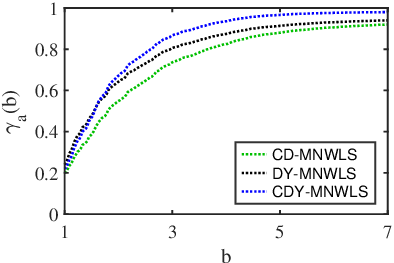}}
	\hfill
	\subfigure[The number of vector steepest descent evaluations]{%
		\includegraphics[width=0.31\textwidth]{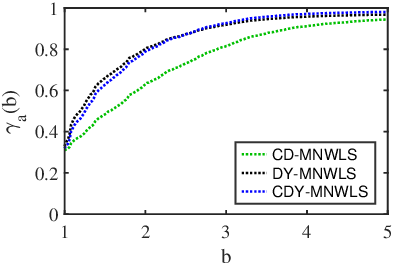}}
	\hfill
	\subfigure[CPU time]{%
		\includegraphics[width=0.31\textwidth]{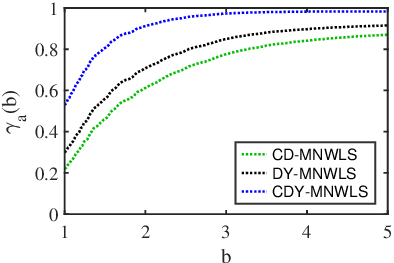}}
	
	\caption[]{Performance profiles of three max-type nonmonotone conjugate gradient methods (continued).}
\end{figure}

\begin{figure}[!htbp]
	\centering
	\setcounter{subfigure}{0}
	\subfigure[Iterations]{
		\includegraphics[width=5.5cm,height=4cm]{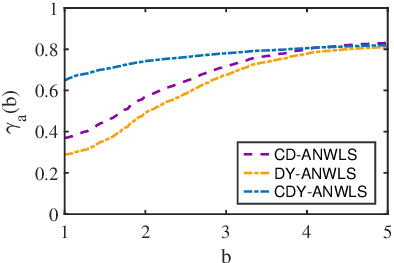}}
	\subfigure[The number of function evaluations]{
		\includegraphics[width=5.5cm,height=4cm]{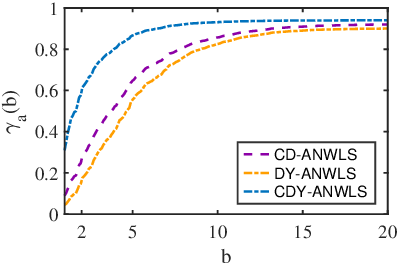}}
	
	\caption{Performance profiles of three average-type nonmonotone conjugate gradient methods, using
		100 initial points per test problem with $m=3$.}
	\label{anwls}
\end{figure}

\begin{figure}[!htbp]
	\ContinuedFloat
	\centering
	\setcounter{subfigure}{2}
	\subfigure[The number of gradient evaluations]{%
		\includegraphics[width=0.31\textwidth]{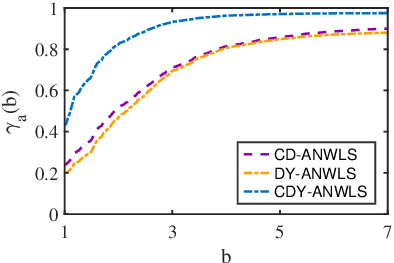}}
	\hfill
	\subfigure[The number of vector steepest descent evaluations]{%
		\includegraphics[width=0.31\textwidth]{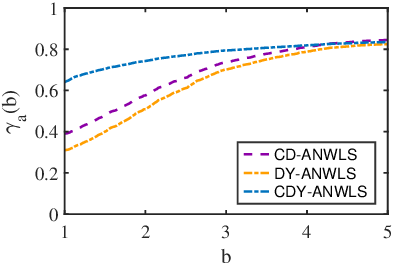}}
	\hfill
	\subfigure[CPU time]{%
		\includegraphics[width=0.31\textwidth]{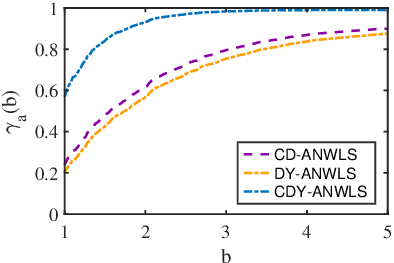}}
	
	\caption[]{Performance profiles of three average-type nonmonotone conjugate gradient methods (continued).}
\end{figure}

\begin{figure}[!htbp]
	\centering
	\setcounter{subfigure}{0}
	\subfigure[Iterations]{
		\includegraphics[width=5.5cm,height=4cm]{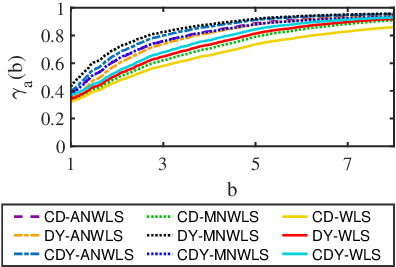}}
	\subfigure[The number of function evaluations]{
		\includegraphics[width=5.5cm,height=4cm]{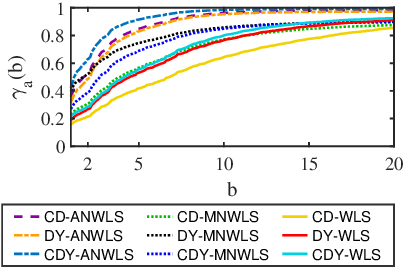}}
	
	\caption{Performance profiles of nine methods, using 100 initial points per test problem with $m=3$.}
	\label{zong}
\end{figure}

\begin{figure}[!htbp]
	\ContinuedFloat
	\centering
	\setcounter{subfigure}{2}
	\subfigure[The number of gradient evaluations]{%
		\includegraphics[width=0.31\textwidth]{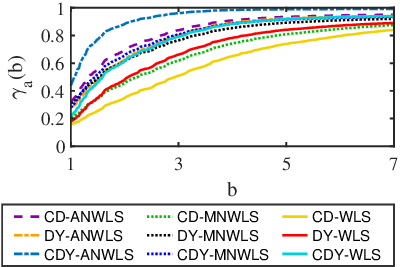}}
	\hfill
	\subfigure[The number of vector steepest descent evaluations]{%
		\includegraphics[width=0.31\textwidth]{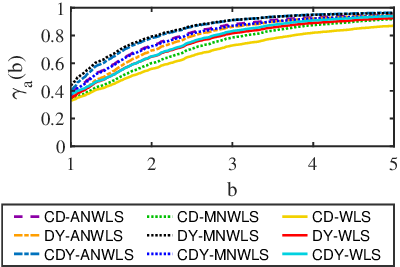}}
	\hfill
	\subfigure[CPU time]{%
		\includegraphics[width=0.31\textwidth]{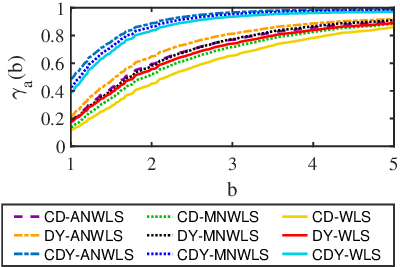}}
	
	\caption[]{Performance profiles of nine methods (continued).}
\end{figure}

\begin{table}[H]
	\centering
	\small
	\renewcommand{\arraystretch}{0.85}
	\setlength{\tabcolsep}{4pt}
	\caption{Numerical results for problems with more than three objectives.}
	\label{mobj}
	\begin{tabular*}{\linewidth}{@{\extracolsep{\fill}}cl*{9}{r}@{}}
		\toprule
		& & \multicolumn{3}{c}{CD} & \multicolumn{3}{c}{DY} & \multicolumn{3}{c}{CDY} \\
		\cmidrule(lr){3-5}\cmidrule(lr){6-8}\cmidrule(lr){9-11}
		Problem & Metric & WLS & MNWLS & ANWLS & WLS & MNWLS & ANWLS & WLS & MNWLS & ANWLS \\
		\midrule
		\multirow{4}{*}{\shortstack{Toi10\\($m=49$)}} & $Iter$ & 99.5 & 99.5 & 78  & 27 & 24.5 & 17 & 19 & 16 & 15.5 \\
		& $N_F$ & 135580.5 & 135580.5 & 123931.5 & 21087 & 20195 & 19342 & 19354.5 & 18961 & 18714\\
		& $N_G$ & 42817.5 & 33660 & 30343.5 &  10197 & 8514 &5742 & 9850.5 & 7425 & 5148    \\
		& $Time$ & 0.7348 & 0.6961 & 0.6725 & 0.2633 & 0.2062 & 0.1835 &  0.2019 & 0.1930 & 0.1832  \\
     	\midrule
		\multirow{4}{*}{\shortstack{Toi10-2\\($m=99$)}} & $Iter$ & 863 & 786 & 781 & 267.5 & 241 & 190 & 194 & 150.5 & 122 \\
		& $N_F$ & 632835 & 591143 & 569488 &  56444 & 55901 & 55142 & 49343 & 47295 & 45912.5 \\
		& $N_G$ & 153762 & 127988 & 117257 & 21511 & 16366 & 15435 & 15337 & 12250  & 10339 \\
		& $Time$ & 4.5910 & 4.2997 & 4.2422  & 0.4314 & 0.4164 & 0.3953 & 0.4038 & 0.3541 & 0.3319   \\
		\bottomrule
	\end{tabular*}
\end{table}

\section{Conclusion}\label{secco}

The nonmonotone line search techniques, such as max-type and average-type (Zhang-Hager) nonmonotone line search techniques, are presented on  Riemannian manifolds.
A novel nonmonotone conjugate gradient method framework for multiobjective optimization on Riemannian manifolds is developed by the nonmonotone line search techniques.
  The convergence results of the proposed nonmonotone methods are established under the vector Polyak-{\L}ojasiewicz inequality and the general conjugate parameter condition that guarantees the sufficient descent property of the search directions.
   The linear convergence rate of the average-type nonmonotone conjugate gradient method is also obtained under the general conjugate parameter condition. As special cases, we present a new hybrid conjugate parameter by the CD and DY parameters on Riemannian manifolds, and show that the new conjugate parameter, CD and DY parameters satisfy the general conjugate parameter condition. These special cases show the applicability of the proposed nonmonotone method.
 Numerical experiments show the competitiveness of the average-type nonmonotone method.

 We observe that the selection of the parameter $\eta$ significantly affects the efficiency of the method, as demonstrated in Section \ref{secex}. In  future work, we shall aim to theoretically investigate how $\eta$ affects the algorithmic performance when it is close to $0$, when it is close to $1$, and when adaptive $\eta$ is used. We will also study the selection condition or switch mechanism of line search under different iterations. Additionally, it is also interesting to investigate whether convergence can be
established without the sufficient descent
condition.

\section*{Acknowledgments}

The authors are grateful to the associated editor and the anonymous referees for their valuable suggestions, insightful comments, and encouragement regarding this paper, which greatly help us to improve the paper.
This work was supported by  the National Natural
Science Foundation of China (No. 12471299, 12071379), the Fundamental Research Funds for the Central Universities (No. SWU-KF26001, SWU-KT25018),
 the Natural Science Foundation of Chongqing (No. CSTB2025NSCQ-GPX0529) and Research Project on Education and Teaching Reform of Southwest University  (2025JY004).
 The second author was supported by the Graduate Research Innovation Program of Chongqing (No. CYB240098). Y. Lv was supported by  the National Natural
Science Foundation of China (No. 12271061).
J. W. Peng was supported by the National Natural
Science Foundation of China (12271071, 11991024) and the Team Project of Innovation
Leading Talent in Chongqing (CQYC20210309536).
The research of Jen-Chih Yao was supported by the Grant MOST (No. 111-2115-M-039-001-MY2).

\section*{Declarations}
All authors contributed equally to this article.

\section*{Conflict of interest}
The authors declare that they have no conflict of interest.

\section*{Data availability}
No datasets were generated or analyzed during this study. The source code supporting the findings of this study is available from the authors upon reasonable request.

\end{document}